\documentclass[pdflatex,sn-mathphys-num]{sn-jnl}

\usepackage{graphicx}%
\usepackage{subcaption}
\usepackage{multirow}%
\usepackage{amsmath,amssymb,amsfonts}%
\usepackage{amsthm}%
\usepackage{mathrsfs}%
\usepackage[title]{appendix}%
\usepackage{xcolor}%
\usepackage{textcomp}%
\usepackage{manyfoot}%
\usepackage{booktabs}%
\usepackage{algorithm}%
\usepackage{algorithmicx}%
\usepackage{algpseudocode}%
\usepackage{listings}%
\usepackage{comment}

\newcommand{\R}{\mathbb{R}}

\newcommand{\<}{\leqslant}
\renewcommand{\>}{\geqslant}

\newcommand{\ph}{\varphi}
\newcommand{\eps}{\varepsilon}
\newcommand{\Sum}{\sum\limits}

\newcommand{\dd}{\mathrm{d}}
\newcommand{\eqd}{\stackrel{\textup{def}}{=}}

\theoremstyle{thmstyleone}%
\newtheorem{theorem}{Theorem}
\newtheorem{lemma}[theorem]{Lemma}
\theoremstyle{thmstyletwo}%
\newtheorem{remark}{Remark}%

\theoremstyle{thmstylethree}%
\newtheorem{definition}{Definition}%

\begin{document}

\title[Delay Lyapunov Function for a Scalar Periodic Equation With Delay]{Construction of the Delay Lyapunov Function for a Scalar Periodic Equation With Delay}


\author*[1]{\fnm{Irina V.} \sur{Aleksandrova}}\email{aleksandrova@iam.uni-bonn.de}

\author[1]{\fnm{Juan J.L.} \sur{Vel\'azquez}}\email{velazquez@iam.uni-bonn.de}


\affil[1]{\orgdiv{Institute for Applied Mathematics}, \orgname{University of Bonn}, \orgaddress{\street{Endenicher Allee 60}, \city{Bonn}, \postcode{D-53115}, \country{Germany}}}




\abstract{
The delay Lyapunov matrix naturally extends the solution to the classical Lyapunov matrix equation to linear time delay systems. This work is devoted to the explicit construction of this matrix, called in the sequel the delay Lyapunov function, for a scalar periodic equation with delay. For this class of equations, the delay Lyapunov function is defined as a solution to a hyperbolic PDE with delay and nonstandard boundary conditions, making its construction highly nontrivial. Our construction is based on 
the fundamental solution of a wave equation and its initial profile, for which a Fredholm integral equation of the second kind is derived. The construction becomes particularly explicit in the special case where the coefficient of the delayed term does not change sign. In this case, a Fourier series expansion of the delay Lyapunov function is obtained, whose coefficients are determined by delay Lyapunov functions associated with a family of auxiliary equations with constant complex-valued coefficients. 
This series expansion makes it possible to express the exponential stability of the periodic equation entirely in terms of its delay Lyapunov function, thereby extending analogous results for equations with constant coefficients. The presented construction is consistent with known results for equations with constant coefficients and is validated numerically. It is potentially useful in a broad range of control problems which typically involve Lyapunov equations.}




\maketitle

\section{Introduction}\label{sec1}
In this work, our goal is to address the explicit construction of the delay Lyapunov function associated to 
scalar periodic equations with delay,
\begin{align}
\label{eq1}
    &\dot x(t) = a_0(t)x(t) + a_1(t) x(t-h),\quad t\>t_0,\\
&x(t_0+\theta) = \ph(\theta),\quad \theta\in [-h,0],
    \notag
\end{align}
where $a_0$ and $a_1$ are continuous time-periodic functions: $a_j(t+T)\equiv a_j(t),$ $j=0,1,$ $h>0$ is a constant delay, and $(t_0,\ph)\in \R_+\times\mathcal{PC}([-h,0],\R).$ More precisely, the delay Lyapunov function refers in this paper to a continuous function $u\!:\;\R^2\to\R$ arising in the integral kernels of the Lyapunov--Krasovskii functional
\begin{align}
v_0\!&:\;\, \R_+\times\mathcal{PC}([-h,0],\R)\to\R, \notag\\
v_0(t,\ph) &= u(t,t) \ph^2(0) +2\ph(0) \int_{-h}^0 u(t,t+\theta+h) a_1(t+\theta+h)\ph(\theta) \textup{d}\theta \label{func_v_0}\\
&+  \int_{-h}^0  \int_{-h}^0 u(t+\theta+h,t+s+h) a_1(t+\theta+h)a_1(t+s+h) \ph(\theta)  \ph(s) \textup{d}s \textup{d}\theta,\notag
\end{align}
which turns out to explicitly solve the defining equation \cite{LetZhab2009,ZhabLet2009IFAC,Gomez2019_periodic}
\begin{align}
\label{derivative_v_0}
\dfrac{\dd v_0(t,x_t(t_0,\ph))}{\dd t} = - w(t) x^2(t,t_0,\ph) \quad \forall \;\,t\>t_0\>0.
\end{align}
Here, $w\!\!:\,\R\to\R$ is a continuous $T$-periodic function, $x(t,t_0,\ph)$ is a solution to an initial-value problem~(\ref{eq1}), and the function $x_t(t_0,\ph)=x(t+\cdot,t_0,\ph)\!:\, [-h,0]\to \mathcal{C}([-h,0],\R),$ $t\>t_0,$ is the state of the delay equation~(\ref{eq1}). The delay Lyapunov function $u$ is defined explicitly in Section~\ref{sec_problem}, see Definition~\ref{def1}.

The theory of delay Lyapunov matrices is well-established for time-invariant time delay systems \cite{InfanteCastelan,Datko1980,Huang,KharZhab2003,Khar_book}.
These matrices have not only found numerous interesting applications in control theory \cite{Jarlebring2011,CritDel,Gomez2025,Khar_book}, which is hardly surprising given that the defining equation~(\ref{derivative_v_0}) can be viewed as a particular case of an abstract Lyapunov equation, but they are also of particular interest because they encode all the information about the stability of a time delay system. Stability criteria for retarded-type systems with constant coefficients, formulated entirely in terms of delay Lyapunov matrices, were established in \cite{Mondie2012,EgMond2013} for a scalar equation and in \cite{GomEgMond2019,MondieRev2022,AlBel2025} for the matrix case. For linear periodic time delay systems, however, this theory is considerably less developed, with a particular lack of efficient methods for constructing delay Lyapunov matrices.

At the same time, the stability theory of such systems is relatively well established. The Floquet theory, to the extent that it is available for time delay systems, has been developed in \cite{Hahn1961,Stokes1962,Shimanov1963,Zverkin,HaleVerduyn}. It is known that a linear periodic time delay system is exponentially stable, if and only if the spectrum of its monodromy operator lies inside the unit circle. Some more recent spectrum-based approaches to study stability based on auxiliary initial/boundary value problems for ordinary differential equations are available in~\cite{Dolgii2006,MichielsFenzi2020}, while characteristic matrices for linear periodic delay equations have been studied in \cite{SieberSzalai2011,deWolff2023}. A survey \cite{Qesmi_Survey} motivates the study of periodic time delay systems by a wide range of models arising in epidemiology, biology, and engineering, see also \cite{Stepan_Act_wait}. However, a discussion of stability in \cite{Qesmi_Survey} is limited to Floquet theory, while no attention to Lyapunov methods is given.

Nonetheless, the delay Lyapunov matrix introduced for periodic time delay systems in \cite{LetZhab2009}, just as in the time-invariant case, can be used to formulate necessary conditions for stability \cite{Gomez2016}, to study robustness \cite{Gomez2019_periodic} and to perform $\mathcal H_2$ analysis in control theory \cite{MichGom2020}. This motivates developing constructive methods for its computation. Recently, as a generalization of the periodic Lyapunov equation for ODEs \cite{BolzernColaneri1988}, it was shown that the delay Lyapunov matrix exists and is unique, if and only if the monodromy operator of the underlying system has no reciprocal eigenvalues \cite{Egorov2025,SIAM_2026}. However, construction of delay Lyapunov matrices remains a significant gap in the theory. For the case when the delay and the period are equal, a numerical method was proposed in \cite{Gomez2019_periodic}. To the best of our knowledge, the only available analytical constructions are those in \cite{AlVel_Lyap_matr_scalar,AlVel_Lyap_matr_vector}.

Building on our previous work \cite{AlVel_Lyap_matr_scalar}, the goal of this paper is to derive explicit formulas for the delay Lyapunov matrix, referred to as the delay Lyapunov function throughout this paper, for  equation~(\ref{eq1}) with a delay equal to the period. Despite the simplicity of the equation itself, the determination of its delay Lyapunov function based on Definition~\ref{def1} is essentially nontrivial, as are the constructions we present. In Section~\ref{sec_main}, the delay Lyapunov function is represented in terms of the fundamental solution of a wave equation and its initial profile, for which a Fredholm integral equation of the second kind is derived. In Section~\ref{sec_constant}, the construction is validated for a particular case of constant coefficients, whereas the case where the coefficient $a_1$ is of constant sign is addressed in Section~\ref{sec_a1_const_sign}. There, a closed-form representation of the delay Lyapunov function as a Fourier series is given. Surprisingly, the coefficients of the series are expressed in terms of the delay Lyapunov functions associated with an auxiliary family of equations with constant complex-valued coefficients. Using our explicit Fourier series representation, we establish stability criteria for equation~(\ref{eq1}) expressed entirely in terms of its delay Lyapunov function in Section~\ref{sec_stability_criteria}, which extends the results of \cite{Mondie2012,EgMond2013} to equations with periodic coefficients. The constructions are validated numerically in Section~\ref{sec_numerics}.





\textbf{Notation.} The symbols $u_t=\frac{\partial u}{\partial t},$ $u_s=\frac{\partial u}{\partial s}$ denote partial derivatives of a function $u(t,s)$ with respect to $t$ and $s,$ respectively, and $u_{ts}=\frac{\partial^2 u}{\partial t \partial s};$ $H(t)$ is the Heaviside step function, $H(t)=1$ for $t\>0,$ and $H(t)=0$ for $t<0;$ $\delta(t)$ is the Dirac delta distribution; $\sigma(M)$ stands for the spectrum of a matrix or an operator $M$ depending on the context; $\R_+$ stands for the set of nonnegative real numbers; $\mathcal{C}([a,b],\R)$ and $\mathcal{PC}([a,b],\R)$ denote the spaces of continuous and piecewise continuous real-valued functions defined on $[a,b],$ respectively; $\ker(\mathcal A)$ denotes the kernel of a linear operator $\mathcal A.$

\section{Problem statement}\label{sec_problem}

The delay Lyapunov function which completely determines the Lyapunov--Krasovskii functional~(\ref{func_v_0}) is defined as follows.
\begin{definition} \textup{\cite{LetZhab2009,ZhabLet2009IFAC}}
\label{def1}
     Given a continuous $T$-periodic function $w(t),$ a continuous function $u\!:\,\R^2\to\R$ is called \textit{the delay Lyapunov function} of equation~(\ref{eq1}), if it satisfies the following properties:
\begin{align}
\label{dyn_prop_scal}
    \dfrac{\partial u(t,s)}{\partial t} &= -a_0(t) u(t,s) - a_1(t+h) u(t+h,s),\quad s>t,\\
    \label{alg_prop_scal}
    \dfrac{\dd u(t,t)}{\dd t} &= -2 a_0(t) u(t,t) - 2 a_1(t+h) u(t,t+h) - w(t),\\
    \label{sym_prop_scal}
    u(t,s) &= u(s,t),
    \\
    u(t,s) &= u(t+T,s+T).\label{period_prop}
\end{align}
\end{definition}
In Definition~\ref{def1}, (\ref{dyn_prop_scal}) is a hyperbolic PDE with delay, equation~(\ref{alg_prop_scal}) provides a non-standard delay-dependent boundary condition for this PDE, while (\ref{sym_prop_scal}) and (\ref{period_prop}) stand for the symmetry and periodicity properties, respectively.

\begin{remark}
The meaning of the boundary condition~(\ref{alg_prop_scal}) is that
\begin{equation}
\label{alg_prop_scal_meaning}
u_t(t,t+0) - u_s(t,t+0) = w(t).
\end{equation}
This is easy to see writing $\dfrac{\dd u(t,t)}{\dd t} = u_t(t,t+0)+u_s(t,t+0)$ and using the dynamic equation~(\ref{dyn_prop_scal}) together with~(\ref{sym_prop_scal}) as $s\to t+0.$
\end{remark}
Even in the special case where the delay and period are equal, constructing the delay Lyapunov function based on Definition~\ref{def1} is a highly nontrivial task, and, to the best of our knowledge, an explicit solution is not available in the literature. The reason is that the PDE problem (\ref{dyn_prop_scal})--(\ref{alg_prop_scal}) is not a standard Cauchy problem, and the initial conditions are replaced by the symmetry and periodicity conditions (\ref{sym_prop_scal}) and (\ref{period_prop}).

The following two specific objectives are addressed in this paper: $(i)$~present an explicit construction of the delay Lyapunov function in the special case where $h=T,$ $(ii)$~demonstrate that, just as in the time-invariant case, the delay Lyapunov function captures all information about the exponential stability of the equation~(\ref{eq1}).
%
Our main results addressing the objective~$(i)$ are presented in Theorem~\ref{thm_main_gen}, without additional assumptions, and in Theorem~\ref{thm_Lyap_fun_explicit} for the case when the coefficient $a_1$ does not change sign. Theorem~\ref{thm_stability_criterion}, in turn, addresses the objective~$(ii)$.



\section{Preliminaries}\label{sec_prelim}
Throughout this paper, the mean values of the coefficients $a_0$ and $a_1$ are denoted by
$$
a_0^* = \dfrac{1}{h}\int_0^h a_0(\theta)\dd\theta,\quad a_1^* = \dfrac{1}{h}\int_0^h a_1(\theta)\dd\theta.
$$
We also consider the following auxiliary equation with constant coefficients:
\begin{gather}
    \label{eq1_averaged}
    \dot y(t) = a_0^*y(t) + a_1^*y(t-h).
\end{gather}

\subsection{Well-posedness of Definition~\ref{def1}}

It has been proven in \cite{LetZhab2009} that, if equation~(\ref{eq1}) is exponentially stable, there exists a unique delay Lyapunov function given by the integral
$$
u(t,s)=\int_{-\infty}^{+\infty} w(\tau)\kappa(\tau,t)\kappa(\tau,s)\dd\tau,
$$
where $\kappa(\tau,t)$ is the fundamental solution of the equation~(\ref{eq1}), see~\cite{Zverkin}. The well-posedness of Definition~\ref{def1} without the exponential stability assumption was established recently in \cite{SIAM_2026}:
\begin{theorem} \textup{\cite{SIAM_2026}}
\label{thm_SIAM_2026}
    The delay Lyapunov function of the equation~\textup{(\ref{eq1})} exists and is unique for any continuous periodic function $w(t),$ if and only if the Lyapunov condition holds, i.e., $$1\notin \sigma(\mathcal U)\overline{\sigma(\mathcal U)},$$ where $\mathcal U$ is the monodromy operator associated to the equation~\textup{(\ref{eq1})}.
\end{theorem}

\begin{remark} Theorem~\ref{thm_SIAM_2026} holds in the general matrix case and for arbitrary values of delay and period. Moreover, the works \cite{LetZhab2009,ZhabLet2009IFAC} deal with multiple delay systems, while the results of \cite{SIAM_2026} can be readily extended to studying the systems with multiple delays as well. This concerns the existence and uniqueness issues of delay Lyapunov matrices, but not their construction, which remains a significant gap in the theory for periodic time delay systems.
\end{remark}

\begin{remark}
\label{remark_Lyapunov_condition} Assume that $h=T.$ Then, 
the set of Floquet multipliers of the equation~(\ref{eq1}) (i.e., the eigenvalues of its monodromy operator) is given by the values $e^{\lambda h},$ where $\lambda$ is an eigenvalue of the equation~(\ref{eq1_averaged}), see \cite{Zverkin}. Consequently, the Lyapunov condition for the equation~(\ref{eq1}) holds, if and only if the equation~(\ref{eq1_averaged}) has no eigenvalues $\lambda_1,\lambda_2\in\mathbb{C}$ with $\lambda_1+\lambda_2=\frac{2\pi n i}{h},$ where $n\in\mathbb{Z}.$ In particular, the Lyapunov condition for the equation~(\ref{eq1}) implies the Lyapunov condition for the equation~(\ref{eq1_averaged}): $\lambda_1+\lambda_2\ne 0$ for any eigenvalues $\lambda_1$ and $\lambda_2$ of the equation~(\ref{eq1_averaged}). The delay Lyapunov function for equation~(\ref{eq1_averaged}) exists and is unique, if and only if the Lyapunov condition holds for this equation, see \cite{Khar_book,Mondie2012,EgMond2013}.
\end{remark}




\subsection{Delay Lyapunov function as a solution of the wave equation}

From now on, we consider the case where $T=h.$

\begin{lemma} \textup{\cite{LetZhab2009,Gomez2019_periodic}}
\label{lemma_wave_eq}
    If $T=h$ then the delay Lyapunov function $u$ of the equation~\textup{(\ref{eq1})} satisfies a delay free wave equation
\begin{align}
\label{PDE}
u_{ts} + a_0(t) u_s +a_0(s)u_t+ \Bigl(a_0(t) a_0(s) - a_1(t) a_1(s)\Bigr) u = 0
\end{align}
on the strip
$
\mathcal{S}= \Bigl\{\,(t,s)\in\R^2:\;t\<s\<t+h\Bigr\}.
$
\end{lemma}
In the sequel, we write equation~(\ref{PDE}) shortly as $\mathcal L[u]=0,$ $(t,s)\in \mathcal{S},$ where
$$
\mathcal L[u] \eqd u_{ts} + a_0(t) u_s +a_0(s)u_t+ \Bigl(a_0(t) a_0(s) - a_1(t) a_1(s)\Bigr) u.
$$
For our construction, we employ the following definition of the fundamental solution of the equation~(\ref{PDE}).

\begin{definition}
\label{def_fund_sol}
A unique function $\Psi(t,s,t_0,s_0)$ which satisfies for $t\<t_0$ and $s\>s_0$ the equation
\begin{align*}
    \mathcal{L}[\Psi](t,s,t_0,s_0) = -\delta(t_0-t)\delta(s-s_0),
\end{align*}
and $\Psi(t,s,t_0,s_0)=0$ for either $t>t_0$ or $s<s_0,$
    is called \textit{the fundamental solution} of the equation~(\ref{PDE}).
\end{definition}
Inspired by \cite{TikhSam}, we can construct the fundamental solution explicitly.
\begin{lemma}
\label{lemma_fund_sol}
The fundamental solution of the equation~\textup{(\ref{PDE})} is given by
\begin{equation}
\label{fund_sol_explicit_Psi}
\Psi(t,s,t_0,s_0) = e^{-\int\limits_{t_0}^t a_0(\theta)\textup{d}\theta - \int\limits_{s_0}^s a_0(\theta)\textup{d}\theta} \mathcal J_0 \left(2\sqrt{\int_t^{t_0} a_1(\tau)\dd\tau \int_{s_0}^s a_1(\tau)\dd\tau}\right)
\end{equation}
for $t\<t_0$ and $s\>s_0,$ where $\mathcal J_0$ is the Bessel function of zero order.
\end{lemma}

\begin{proof} It is known (cf.~\cite{TikhSam}) that the substitution
\begin{equation}
\label{change_u_ph}
   u(t,s) = e^{-\int\limits_{t_0}^t a_0(\theta)\textup{d}\theta - \int\limits_{s_0}^s a_0(\theta)\textup{d}\theta} \ph(t,s)
\end{equation}
brings the equation~(\ref{PDE}) to the form  
\begin{equation}
\label{PDE_simpl}
\ph_{ts} = a_1(t) a_1(s) \ph.
\end{equation}
In the rest of the proof, we show that the fundamental solution of the equation~(\ref{PDE_simpl}) has the form
$$
\Psi_1(t,s,t_0,s_0) = \mathcal J_0 \left(2\sqrt{\int_t^{t_0} a_1(\tau)\dd\tau \int_{s_0}^s a_1(\tau)\dd\tau}\right),\quad t\<t_0,\quad s\>s_0.
$$
Using~(\ref{change_u_ph}), this implies that the function~(\ref{fund_sol_explicit_Psi}) is the fundamental solution of the equation~(\ref{PDE}).

By definition, the fundamental solution~$\Psi_1$ satisfies
$$
\dfrac{\partial^2}{\partial t \partial s}\Psi_1(t,s,t_0,s_0) = a_1(t) a_1(s)\Psi_1(t,s,t_0,s_0) - \delta(t_0-t)\delta(s-s_0).
$$
Integrating this equation for $t\in[t_0-\eps,t_0+\eps],$ $s\in[s_0-\eps,s_0+\eps]$ and then letting $\eps\to +0,$ we obtain that $\Psi_1(t,s,t_0,s_0)=\ph(t,s),$ where
\begin{align*}
    &\ph_{ts}(t,s) = a_1(t) a_1(s) \ph(t,s),\quad t<t_0,\quad s>s_0,\\
    &\ph(t_0,s) = \ph(t,s_0) = 1,\quad t\<t_0,\quad s\>s_0.
\end{align*}
This is a hyperbolic PDE problem with the data along the characteristics.
Integrating, one gets
\begin{align*}
\ph(t,s) = 1 - \int_t^{t_0} \int_{s_0}^{s} a_1(\xi) a_1(\eta) \ph(\xi,\eta) \dd\eta \dd\xi.
\end{align*}
By applying successive approximations starting from $\ph_0(t,s)\equiv 1,$ one writes
\begin{align*}
\ph_1(t,s) &= 1 - \left(\int_t^{t_0} a_1(\xi) \dd\xi\right) \left(\int_{s_0}^{s} a_1(\eta) \dd\eta \right),\\
\ph_2(t,s) &= 1 - \left(\int_t^{t_0} a_1(\xi) \dd\xi\right) \left(\int_{s_0}^{s} a_1(\eta) \dd\eta \right) \\ &+ \left(\int_t^{t_0} a_1(\xi_1)\int_{\xi_1}^{t_0} a_1(\xi_2)\dd\xi_2\dd\xi_1\right) \left(\int_{s_0}^{s}a_1(\eta_1)\int_{s_0}^{\eta_1} a_1(\eta_2) \dd\eta_2  \dd\eta_1 \right),\,\ldots
\end{align*}
Continuing the process, it is easy to see that the fundamental solution $\Psi_1$ is given by the series
\begin{align*}
\Psi_1(t,s,t_0,s_0) = \Sum_{k=0}^{+\infty} \dfrac{(-1)^k}{(k!)^2} \left( \int_t^{t_0} a_1(\xi) \dd\xi \int_{s_0}^{s} a_1(\eta) \dd\eta\right)^k,\quad t\<t_0,\quad s\>s_0,
\end{align*}
which coincides with the desired Bessel function of zero order.
\end{proof}
\begin{remark} If the expression under the square root in~(\ref{fund_sol_explicit_Psi}) is negative, the Bessel function $\mathcal J_0$ becomes the modified Bessel function $I_0,$ which is still analytic and takes real values. 
\end{remark}


%


\section{Construction of the delay Lyapunov function}\label{sec_main}

\subsection{General strategy}
In this section, the construction of the delay Lyapunov function is addressed. Although it follows from Lemma~\ref{lemma_wave_eq} that the delay Lyapunov function solves the delay free wave equation on the strip $\mathcal{S},$ the boundary condition~(\ref{alg_prop_scal}) remains delay-dependent and the problem is still non-standard. Therefore, our strategy is to split the construction problem into two subproblems as follows.

\textbf{Problem~1.} Find the solution of the equation~(\ref{PDE}) on the half-plane $s\>t$
with the following initial conditions:
\begin{align}
\label{PDE_initial_cond}
u(t,t)=u_0(t),\quad u_t(t,t)-u_s(t,t)=w(t),
\end{align}
where $u_0(t)$ is a continuously differentiable $h$-periodic function.

\textbf{Problem~2.}
Construct an integral equation for the unknown initial function $u_0(t)$ using the boundary condition~(\ref{alg_prop_scal}) in such a way that the solution to the Problem~1 coincides with the delay Lyapunov function on the strip $\mathcal{S}.$ 

\begin{remark}
    Since $u_t-u_s$ is proportional to the normal derivative of $u$ with respect to the boundary $s=t,$ the solution to Problem~1 exists and is unique for any initial function $u_0$ \cite{TikhSam}. Although the delay Lyapunov function is only known to satisfy the equation $\mathcal L [u] = 0$ on the strip $\mathcal S$ and no initial condition $u_0$ is available, we propose to start with solving the classical Problem~1. After that the problem reduces to determining the initial function $u_0.$
\end{remark}

\subsection{Representation formula for the delay Lyapunov function}

In this section, the Problem~1 is addressed. The following result is inspired by~\cite{TikhSam}.
\begin{theorem}
\label{thm_repr_formula}
Given an initial function $u_0(t)=u(t,t),$ the delay Lyapunov function admits a representation
\begin{align}
\label{formula_u}
u (t,s) &= 
\dfrac{1}{2}\Biggl[\biggl( u_0(t)e^{-\int_t^s a_0(\theta)\dd\theta}+u_0(s)e^{\int_t^s a_0(\theta)\dd\theta}\biggr)
\\
\notag
&+\int_t^s \left(\dfrac{\partial \Psi(t,s,\xi,\eta)}{\partial \xi} - \dfrac{\partial \Psi(t,s,\xi,\eta)}{\partial \eta} \right)\Biggl|_{\eta=\xi} u_0(\xi) \dd \xi
\\
&- \int_t^s \Psi(t,s,\xi,\xi)  w(\xi) \dd \xi \Biggr],\quad t\<s\<t+h,\notag
\end{align}
where $\Psi$ is the fundamental solution of the wave equation~\textup{(\ref{PDE})} given by the formula~\textup{(\ref{fund_sol_explicit_Psi})}.
\end{theorem}

\begin{proof} \textit{Part~\textup{1.} Reduction to a nonhomogeneous problem on the whole plane.} Let $u$ be the solution to the wave equation $\mathcal L[u]=0$ with the initial conditions~(\ref{PDE_initial_cond}) on the half-plane $s\>t.$ Now, we introduce an auxiliary function
\begin{align*}
\tilde{u}(t,s) = \begin{cases}
    u(t,s),\quad &s\>t,\\
    0,\quad &s<t,
\end{cases}
\end{align*}
which is defined on the whole plane $\mathbb{R}^2.$ Writing this function as
$
\tilde{u}(t,s) = u(t,s) H(s-t)
$
and calculating $\mathcal L[\tilde{u}],$ we get
\begin{align*}
   \mathcal{L}[\tilde{u}] &= \mathcal{L}[u] H(s-t) + u_t(t,t)\delta(s-t) - u(t,t) \delta'(s-t).
\end{align*}
We arrive at the conclusion that the function $\tilde{u}$ solves 
the following nonhomogeneous problem on the whole plane $\mathbb{R}^2:$
\begin{align}
\label{eq_nonhomogeneous}
\mathcal{L}[\tilde{u}] &= f(t,s),\quad (t,s)\in\R^2, \\
f(t,s) &= u_t(t,t)\delta(s-t) - u_0(t) \delta'(s-t). \notag
\end{align}
In the sequel, we write the solution to the problem~\textup{(\ref{eq_nonhomogeneous})} which by construction coincides on the strip $\mathcal S$ with the delay Lyapunov function.

\textit{Part~\textup{2.} Solution to the problem~\textup{(\ref{eq_nonhomogeneous})}.}
Since the function $\tilde u(t,s)=0$ for $s<t,$ the desired 
solution $\tilde u$ of equation~(\ref{eq_nonhomogeneous}) can be written in terms of the fundamental solution $\Psi$  as follows:
\begin{equation}
\label{u_tilde_solution}
\tilde{u}(t,s) = -\int\int_{\R^2} \Psi(t,s,t_0,s_0)f(t_0,s_0)\dd t_0 \dd s_0.
\end{equation}
Indeed, due to the linearity of $\mathcal{L}$ and since $\mathcal{L}$ is applied in the variables $t,s,$ one can write
\begin{align*}
\mathcal{L}[\tilde{u}] &= -\int\int_{\R^2} \mathcal{L}[\Psi](t,s,t_0,s_0) f(t_0,s_0)\dd t_0 \dd s_0 \\
&=\int\int_{\R^2} \delta(t_0-t)\delta(s-s_0) f(t_0,s_0)\dd t_0 \dd s_0 = f(t,s).
\end{align*}
We now compute the double integral in (\ref{u_tilde_solution}) with the function $f$ defined in (\ref{eq_nonhomogeneous}):
\begin{align*}
\tilde{u}(t,s) = I_1 + I_2,
\end{align*}
where
\begin{align*}
I_1 &= -\int\int_{\R^2}\Psi(t,s,t_0,s_0) H(t_0-t) H(s-s_0) u_t(t_0,t_0)\delta(s_0-t_0) \dd t_0 \dd s_0,\\
I_2 &=\int\int_{\R^2}\Psi(t,s,t_0,s_0) H(t_0-t) H(s-s_0) u_0(t_0) \delta'(s_0-t_0) \dd t_0 \dd s_0.
\end{align*}
Letting $s\>t,$ we first compute the term $I_1$ based on the properties of the Dirac delta distribution:
\begin{align*}
I_1
&=-\int_{\R} \Psi(t,s,t_0,t_0) H(t_0-t) H(s-t_0) u_t(t_0,t_0) \dd t_0 = -\int_t^s \Psi(t,s,t_0,t_0) u_t(t_0,t_0) \dd t_0.
\end{align*}
Let us notice that
\begin{align*}
u_t(t_0,t_0) &= \dfrac12 \dfrac{\dd u(t_0,t_0)}{\dd t_0} + \dfrac12 \bigl(u_t(t_0,t_0)-u_s(t_0,t_0)\bigr) = \dfrac12 \left(\dfrac{\dd u_0(t_0)}{\dd t_0} + w(t_0)\right)
\end{align*}
due to~(\ref{PDE_initial_cond}).
Hence,
\begin{align*}
I_1
&=-\dfrac12\int_t^s \Psi(t,s,t_0,t_0) w(t_0) \dd t_0 - \dfrac12\int_t^s \Psi(t,s,t_0,t_0) \dfrac{\dd u_0(t_0)}{\dd t_0} \dd t_0
\\
&=-\dfrac12 \left(\int_t^s \Psi(t,s,t_0,t_0) w(t_0) \dd t_0 + \Psi(t,s,s,s)u_0(s)-\Psi(t,s,t,t)u_0(t)\right. \\&-\left. \int_t^s u_0(t_0)\dfrac{\partial \Psi(t,s,t_0,t_0)}{\partial t_0} \dd t_0 \right).
\end{align*}
To calculate the term $I_2,$ we integrate it by parts with respect to $s_0:$
\begin{align*}
I_2 &=\int\int_{\R^2}\Psi(t,s,t_0,s_0) H(t_0-t) H(s-s_0)   u_0(t_0)  \dd t_0\dd \delta(s_0-t_0) \\
&= - \int_{-\infty}^{+\infty}  H(t_0-t) u_0(t_0)\int_{-\infty}^{+\infty} \dfrac{\partial}{\partial s_0}\Bigl(\Psi(t,s,t_0,s_0) H(s-s_0) \Bigr) \delta(s_0-t_0) \dd s_0 \dd t_0\\
&= - \int_{t}^{+\infty} \!\!\! u_0(t_0) \dfrac{\partial}{\partial s_0}\Bigl(\Psi(t,s,t_0,s_0) H(s-s_0) \Bigr)\Biggl|_{s_0=t_0}\!\! \dd t_0\\
&= - \int_{t}^{+\infty} u_0(t_0) \dfrac{\partial \Psi(t,s,t_0,s_0)}{\partial s_0}\Biggl|_{s_0=t_0} H(s-t_0)  \dd t_0 
+ \int_{t}^{+\infty}  u_0(t_0) \Psi(t,s,t_0,t_0)\\ &\times \delta(s-t_0)  \dd t_0
= u_0(s) \Psi(t,s,s,s) - \int_{t}^{s} u_0(t_0) \dfrac{\partial \Psi(t,s,t_0,s_0)}{\partial s_0}\Biggl|_{s_0=t_0} \!\!\dd t_0,\quad s\>t.
\end{align*}
Combining now the terms $I_1$ and $I_2$ and taking into account that the formula~(\ref{fund_sol_explicit_Psi}) implies
\begin{align*}
\Psi(t,s,s,s)&=e^{\int_t^s a_0(\theta)\dd\theta},\quad \Psi(t,s,t,t)=e^{-\int_t^s a_0(\theta)\dd\theta},\quad s\>t,
\end{align*}
we arrive at the desired conclusion.
\end{proof}

\subsection{Construction of the equation for~$u_0$}\label{subsec2}
The aim of this section is to construct the integral equation for the unknown initial function~$u_0,$ having at hand the boundary condition~(\ref{alg_prop_scal}) and the representation formula~(\ref{formula_u}) together with the periodicity condition $u_0(t+h)\equiv u_0(t)$. We start with an auxiliary lemma in Section~\ref{subsubsec_lemmas_aux} and then address the main problem in Section~\ref{subsubsec_Fredhom_u0}.

\subsubsection{An auxiliary lemma}\label{subsubsec_lemmas_aux}
Consider an auxiliary equation
\begin{equation}
\label{eq_integrodiff_auxiliary}
\dfrac{\dd\ph(t)}{\dd t} = b(t)\ph(t) + \int_t^{t+h} G(t,\xi)\ph(\xi)\dd\xi + f(t)
\end{equation}
with the conditions
\begin{align}
\label{aux_cond}
&b(t+h)=b(t),\quad G(t+h,\xi+h)=G(t,\xi), \\ &\ph(t+h)=e^{2\mu} \ph(t),\quad f(t+h)=e^{2\mu} f(t).\notag
\end{align}
\begin{lemma}
\label{lem_Fredholm}
For  $\mu\ne 0,$ the
equation~\textup{(\ref{eq_integrodiff_auxiliary})} with the conditions~\textup{(\ref{aux_cond})} is equivalent to an integral equation
\begin{equation}
\label{eq_integr_auxiliary}
\ph(t) = g(t) + \int_t^{t+h} R(t,\xi)\ph(\xi)\dd\xi.
\end{equation}
Here,
\begin{align*}
R(t,\xi) &= \dfrac{1}{e^{2\mu}-1} \left(b(\xi)+e^{2\mu}\int_{\xi-h}^\xi G(\tau,\xi)\dd \tau \right)-\int_{t}^\xi G(\tau,\xi)\dd \tau,\quad t\<\xi\<t+h,\\
g(t) &= \dfrac{1}{e^{2\mu}-1}\int_t^{t+h}f(\xi)\dd\xi.
\end{align*}
\end{lemma}

\begin{proof}
    First of all, let us mention some trivial properties of the functions involved:
    \begin{align*}
    \dfrac{\partial R(t,\xi)}{\partial t} = G(t,\xi),\quad g'(t)=f(t),\quad  R(t+h,\xi+h) = R(t,\xi).
    \end{align*}
    Introducing
     \begin{align*}
I(t)=\int_t^{t+h} R(t,\xi)\ph(\xi)\dd\xi,
 \end{align*}
it is straightforward to calculate
    \begin{align*}
I'(t) &= \bigl(e^{2\mu}R(t,t+h) - R(t,t)\bigr)\ph(t) + \int_t^{t+h} G(t,\xi)\ph(\xi)\dd\xi \\
&= b(t)\ph(t) + \int_t^{t+h} G(t,\xi)\ph(\xi)\dd\xi,\quad I(t+h)=e^{2\mu} I(t).
    \end{align*}
    Now, equations~(\ref{eq_integrodiff_auxiliary}) and (\ref{eq_integr_auxiliary}), respectively, can be written as
    \begin{align*}
\ph'(t) &= I'(t) + f(t),\\
\ph(t) &= I(t) + g(t).
    \end{align*}
    It is easy to see the equivalence, integrating the first equation from $t$ to $t+h$ and using the properties $\ph(t+h)=e^{2\mu} \ph(t),$ $I(t+h)=e^{2\mu} I(t)$ and the definition of $g.$
\end{proof}

\subsubsection{The integral equation for the function $u_0$}
\label{subsubsec_Fredhom_u0}
The formula~(\ref{formula_u}) represents the delay Lyapunov function through the initial function $u_0.$ In order to determine this function,
we now write the ODE boundary condition~(\ref{alg_prop_scal}) as
\begin{align}
\label{alg_prop_simplified}
\dfrac{\dd u_0(t)}{\dd t} = -2 a_0(t) u_0(t) - 2 a_1(t) u(t,t+h) - w(t).
\end{align}
The term $u(t,t+h)$ in~(\ref{alg_prop_simplified}) is unknown; however, it can be expressed through $u_0$ using the formula~(\ref{formula_u}).
Taking the periodicity condition~$u_0(t)=u_0(t+h)$ into account, we obtain from (\ref{formula_u}) that
\begin{align*}
u (t,t+h) &= 
 \cosh[a_0^* h] u_0(t)
+\dfrac{1}{2}\int_t^{t+h} F(t,\xi) u_0(\xi) \dd \xi
- \dfrac{1}{2}\int_t^{t+h} \Psi(t,t+h,\xi,\xi)  w(\xi) \dd \xi, \\
F(t,\xi) &= \left(\dfrac{\partial \Psi(t,t+h,\xi,\eta)}{\partial \xi} - \dfrac{\partial \Psi(t,t+h,\xi,\eta)}{\partial \eta} \right)\Biggl|_{\eta=\xi}.
\end{align*}
Substituting this in~(\ref{alg_prop_simplified}), we get that an unknown function $u_0$ satisfies the following integro-differential equation together with the periodicity condition
\begin{align}
\label{eq_integrodiff_u0}
&\dfrac{\dd u_0(t)}{\dd t} = -2\bigl(a_0(t)+\cosh[a_0^* h]a_1(t)\bigr) u_0(t) - a_1(t) \int_t^{t+h} F(t,\xi)  u_0(\xi) \dd \xi + C(t),\\
&u_0(t+h) = u_0(t).\notag
 \end{align}
Here,
$$
 C(t) = -w(t)+ a_1(t) \int_t^{t+h} \Psi(t,t+h,\xi,\xi)w(\xi) \dd \xi.
$$
We would like to apply Lemma~\ref{lem_Fredholm} to the equation~(\ref{eq_integrodiff_u0}). Unfortunately, it is not directly applicable, since $\mu=0$ due to the periodicity of the function $u_0.$ To overcome this problem, let us consider an exponential change of variables
$$
u_0(t) = e^{-2\int_0^t \beta(\theta)\dd\theta} \psi(t),
$$
where $\beta(\theta)$ is an $h$-periodic function with $\beta^*=\frac{1}{h}\int_0^h\beta(\theta)\dd\theta\ne 0.$ The problem for the function $\psi$ takes the form
\begin{align*}
&\dfrac{\dd\psi(t)}{\dd t} = 2\bigl(\beta(t) -a_0(t)-\cosh[a_0^* h]a_1(t)\bigr)\psi(t)\\ &\phantom{= 2ss\,\,}- a_1(t) \int_t^{t+h} F(t,\xi) e^{-2 \int_t^{\xi}\beta(\theta)\dd\theta} \psi(\xi) \dd\xi + e^{2 \int_0^{t}\beta(\theta)\dd\theta} C(t),\\
&\psi(t+h)=e^{2\beta^* h} \psi(t),
\end{align*}
which now satisfies the conditions of Lemma~\ref{lem_Fredholm}, since $\beta^*\ne 0.$  From now on, we choose $\beta(\theta)=a_0(\theta)+a_1(\theta)$ for further convenience. One of the reasons for such choice is that $\beta^*=a_0^*+a_1^*\ne 0$ under the Lyapunov condition, because zero is not an eigenvalue of the equation~(\ref{eq1_averaged}), see Remark~\ref{remark_Lyapunov_condition}. In other words, no unnecessary restrictions on functions $a_0$ and $a_1$ are imposed. Another reason is that such choice allows canceling some terms related to $a_0$ in the equation.
\begin{lemma}
\label{lemma_integrodiff_psi}
    The function $\psi(t) = e^{2\int_0^t (a_0(\theta)+a_1(\theta))\dd\theta}u_0(t)$ satisfies the problem
\begin{align}
\label{integrodiff_psi}
&\dfrac{\dd\psi(t)}{\dd t} = 2\kappa a_1(t) \psi(t) +\kappa_1 a_1(t) \int_t^{t+h} a_1(\xi) G_1 \left( \int_t^\xi a_1(\theta)\dd\theta\right) \psi(\xi) \dd\xi + f(t),\\
\notag &\psi(t+h)=e^{2(a_0^*+a_1^*) h} \psi(t).
\end{align}
Here,
\begin{align*}
\kappa &= 1 - \cosh[a_0^* h],\quad \kappa_1 = a_1^* h\, e^{-a_0^* h},\quad G_1(y) = e^{-2 y} \dfrac{\mathcal J_1 \left(2\sqrt{y(a_1^* h - y)}\right)}{\sqrt{y(a_1^* h - y)}},\\
f(t) &= - B(t) w(t)  + e^{-a_0^* h} a_1(t) \int_t^{t+h} G_0 \left( \int_t^\xi a_1(\theta)\dd\theta\right) B(\xi) w(\xi) \dd\xi,\\
B(t) &= e^{2 \int_0^{t}(a_0(\theta)+a_1(\theta))\dd\theta},\quad 
G_0(y) = e^{-2 y} \mathcal J_0 \left(2\sqrt{y(a_1^* h - y)}\right).
\end{align*}
\end{lemma}
\begin{proof}[Proof.] The result follows by substituting the expression for $\beta$ and the expression~(\ref{fund_sol_explicit_Psi}) for the fundamental solution in the previous equation. In particular, a direct substitution yields
\begin{align*}
F(t,\xi) &=e^{2\int\limits_{t}^\xi a_0(\theta)\textup{d}\theta} e^{-a_0^* h} \left(\dfrac{\partial \Psi_1(t,t+h,\xi,\eta)}{\partial \xi} - \dfrac{\partial \Psi_1(t,t+h,\xi,\eta)}{\partial \eta} \right)\Biggl|_{\eta=\xi}\\
 &= -\kappa_1 a_1(\xi) e^{2\int\limits_{t}^\xi a_0(\theta)\textup{d}\theta}  \dfrac{\mathcal{J}_1 \left(2\sqrt{\int_t^{\xi} a_1(\theta)\dd\theta \int_{\xi}^{t+h} a_1(\theta)\dd\theta}\right)}{\sqrt{\int_t^{\xi} a_1(\theta)\dd\theta \int_{\xi}^{t+h} a_1(\theta)\dd\theta}},
\end{align*}
where $\mathcal{J}_1$ is the Bessel function of the first order.
\end{proof}

We can now apply Lemma~\ref{lem_Fredholm} to the equation~(\ref{integrodiff_psi}):

\begin{lemma}
\label{lemma_integral_eq_u0}
    If $a_0^*+a_1^*\ne 0$ then the initial function $u_0(t)=u(t,t)$ solves the integral equation
    \begin{align}
\label{Fredholm_u0}
u_0(t) = B^{-1}(t)g(t) + B^{-1}(t)\int_t^{t+h} R(t,\xi) B(\xi) u_0(\xi)\dd\xi,
\end{align}
together with the periodicity condition $u_0(t+h)=u_0(t),$ where
\begin{align*}
R(t,\xi) &= a_1(\xi) \left(K  - \kappa_1 \int_{0}^{\int_{t}^\xi a_1(\theta)\dd\theta} G_1(\tau)\dd\tau \right), \\
g(t) &= \int_t^{t+h} B(\tau) w(\tau) \left[K_1 - e^{-a_0^* h} \int_0^{\int_{t}^\tau a_1(\theta)\dd\theta} G_0(\xi)\dd\xi \right]\dd\tau,\\
K &= e^{-a_0^* h} - \dfrac{2}{e^{(a_0^*+a_1^*)h}+1},\quad K_1 = \dfrac{a_1^* h e^{(a_0^*+a_1^*)h}-1}{e^{2(a_0^*+a_1^*)h}-1}.
\end{align*}
\end{lemma}
\begin{proof}[Proof.]
Applying Lemma~\ref{lem_Fredholm} to the equation~(\ref{integrodiff_psi}), we get the following integral equation for the function $\psi(t) = B(t) u_0(t)\!:$
\begin{align*}
\psi(t) &= g(t) + \int_t^{t+h} R(t,\xi)\psi(\xi)\dd\xi,\\
R(t,\xi) &= \dfrac{ a_1(\xi)}{e^{2\mu}-1} \left( 2\kappa+\kappa_1 e^{2\mu} \int_{\xi-h}^\xi a_1(\tau) G_1 \left( \int_{\tau}^\xi a_1(\theta)\dd\theta \right) \dd \tau \right)\\ &-\kappa_1 a_1(\xi)\int_{t}^\xi a_1(\tau) G_1 \left( \int_{\tau}^\xi a_1(\theta)\dd\theta \right) \dd \tau,\quad t\<\xi\<t+h,\\
g(t) &= \dfrac{1}{e^{2\mu}-1}\int_t^{t+h}f(\xi)\dd\xi,
\end{align*}
where $\mu=(a_0^*+a_1^*)h\ne 0.$ First, we compute the integral kernel of the equation. To this end, we
introduce the functions
$$
V_1(y) = \int_0^y G_1(\tau)\dd\tau,\quad y(\tau) =  \int_{\tau}^\xi a_1(\theta)\dd\theta.
$$
Then, using the chain rule and the fundamental theorem of calculus, we get
\begin{align*}
&\int_{t}^\xi a_1(\tau) G_1 \left( \int_{\tau}^\xi a_1(\theta)\dd\theta \right) \dd \tau = - \int_{t}^\xi y'(\tau) G_1(y(\tau))\dd \tau \\ &=  - \int_{t}^\xi  \dfrac{\dd}{\dd\tau} V_1(y(\tau))\dd \tau = -V_1(y(\xi)) + V_1(y(t)) = V_1(y(t)) = \int_{0}^{\int_{t}^\xi a_1(\theta)\dd\theta} G_1(\tau)\dd\tau.
\end{align*}
In particular,
\begin{align*}
&\int_{\xi-h}^\xi a_1(\tau) G_1 \left( \int_{\tau}^\xi a_1(\theta)\dd\theta \right) \dd \tau = V_1(a_1^* h) =\int_{0}^{a_1^* h} G_1(\tau)\dd\tau.
\end{align*}
The expression for $V_1(a_1^* h)$ can be calculated using~(\ref{Integral_appendix_2}):
$$
V_1(a_1^* h)= \dfrac{(1-e^{-a_1^* h})^2}{a_1^* h}.
$$
Substituting this in $R,$ we get the desired expression.

Now, we  compute the source of the equation:
\begin{align*}
g(t) &= \dfrac{1}{e^{2\mu}-1}\left[-\int_t^{t+h}B(\xi) w(\xi)\dd\xi + e^{-a_0^* h}\right.\\ &\times \left.\int_t^{t+h} a_1(\xi) \int_\xi^{\xi+h} G_0 \left( \int_\xi^\tau a_1(\theta)\dd\theta\right) B(\tau) w(\tau) \dd\tau \dd\xi\right].
\end{align*}
It is convenient to interchange the order of integration in the double integral:
\begin{align*}
&\int_t^{t+h} a_1(\xi) \int_\xi^{\xi+h} G_0 \left( \int_\xi^\tau a_1(\theta)\dd\theta\right) B(\tau) w(\tau) \dd\tau \dd\xi\\
&=\int_t^{t+h}B(\tau) w(\tau)  \int_t^{\tau}a_1(\xi)G_0 \left( \int_\xi^\tau a_1(\theta)\dd\theta\right)\dd\xi\dd\tau  \\
&+ \int_{t+h}^{t+2h} B(\tau) w(\tau)\int_{\tau-h}^{t+h} a_1(\xi)G_0 \left( \int_\xi^\tau a_1(\theta)\dd\theta\right)\dd\xi\dd\tau\\
&=\int_t^{t+h}B(\tau) w(\tau)  \int_t^{\tau}a_1(\xi)G_0 \left( \int_\xi^\tau a_1(\theta)\dd\theta\right)\dd\xi\dd\tau  \\
&+ \int_{t}^{t+h} B(s+h) w(s)\int_{s}^{t+h} a_1(\xi)G_0 \left( \int_\xi^{s+h} a_1(\theta)\dd\theta\right)\dd\xi\dd s.
\end{align*}
Similarly to our computation for $R,$ we can compute the inner integrals here as
\begin{align*}
&\int_t^{\tau}a_1(\xi)G_0 \left( \int_\xi^\tau a_1(\theta)\dd\theta\right)\dd\xi = \int_0^{\int_t^\tau a_1(\theta)\dd\theta} G_0(y)\dd y,\\
&\int_{s}^{t+h} a_1(\xi)G_0 \left( \int_\xi^{s+h} a_1(\theta)\dd\theta\right)\dd\xi = -\int_0^{\int_t^s a_1(\theta)\dd\theta} G_0(y)\dd y + \int_0^{a_1^* h} G_0(y)\dd y\\
&= -\int_0^{\int_t^s a_1(\theta)\dd\theta} G_0(y)\dd y + a_1^* h e^{-a_1^* h},
\end{align*}
where (\ref{Integral_appendix_1}) is used. It remains to note that $B(s+h) = e^{2(a_0^*+a_1^*)h}B(s),$ as well as to gather all the terms in $g(t)$ to get the desired expression for the source. Finally, we rewrite the integral equation in terms of the initial function $u_0$ instead of $\psi.$
\end{proof}

\begin{remark}
\label{remark_integral_Fredholm}
Thanks to the periodicity of $u_0,$ the equation~(\ref{Fredholm_u0}) is nothing else but a Fredholm integral equation of the second kind when restricted to $t\in [0,h].$ Indeed, since
    \begin{align*}
\int_t^{t+h} R(t,\xi) B(\xi) u_0(\xi)\dd\xi = \int_t^{h} R(t,\xi)B(\xi) u_0(\xi)\dd\xi + e^{2(a_0^*+a_1^*)h}\int_0^{t} R(t,\xi+h)B(\xi) u_0(\xi)\dd\xi
\end{align*}
for $t\in [0,h],$ the equation~(\ref{Fredholm_u0}) can be written as
\begin{align}
\label{Fredholm_short_u0}
u_0 = g_1 + \mathcal A u_0,\quad \mathcal A\!:\;\mathcal{C}([0,h],\R)\to \mathcal{C}([0,h],\R),
\end{align}
where
\begin{align*}
g_1(t)&=B^{-1}(t)g(t),\quad
(\mathcal A u_0)(t) =  \int_0^h R_1(t,\xi)u_0(\xi)\dd\xi,\\
R_1(t,\xi) &= B^{-1}(t)B(\xi) \Bigl[ R(t,\xi)  H(\xi-t) + e^{2(a_0^*+a_1^*)h} R(t,\xi+h) H(t-\xi) \Bigr],\;\, t,\xi\in[0,h].
\end{align*}
The kernel $R_1$ is discontinuous along the line $t=\xi,$ with the size of the jump
$$
R_1(t,t+0)-R_1(t,t-0) = 2\kappa a_1(t).
$$
\end{remark}
\begin{remark}
The linear operator $\mathcal A$ is compact on $\mathcal{C}([0,h],\R),$ and therefore, the Fredholm alternative applies to the equation~(\ref{Fredholm_short_u0}), see \textup{\cite{KolmFomin}}. That is, equation~(\ref{Fredholm_short_u0}) has a unique solution for any $g_1\in \mathcal{C}([0,h],\R),$ if and only if $\,\ker(I-\mathcal A)=\{0\},$ i.e., the only solution to the corresponding homogeneous equation is the trivial one.
\end{remark}

\subsection{Summary}
The developments of this section are summarized in the following theorem.

\begin{theorem}
\label{thm_main_gen}
    If $a_0^*+a_1^*\ne 0$ and $\,\ker(I-\mathcal A)=\{0\}$ then
    
    $(i)$ the Lyapunov condition holds,
    
    $(ii)$ given a continuous function $w,$ the unique delay Lyapunov function of equation~\textup{(\ref{eq1})} is determined on the strip $\mathcal S$ by the formula~\textup{(\ref{formula_u})}, where $u_0$ 
    is a unique solution of the equation~\textup{(\ref{Fredholm_short_u0})} extended periodically to $\R.$ 
\end{theorem}
\begin{proof}
It has been shown in~\cite{SIAM_2026} that, if the Lyapunov condition is violated then there exists a nontrivial delay Lyapunov function $\hat{u}(t,s)$ associated with $w(t)\equiv 0.$ Taking into account the structure of $g$ in (\ref{Fredholm_u0}), we conclude that the corresponding initial function $\hat{u}_0(t)=\hat{u}(t,t)$ solves the homogeneous equation $\hat{u}_0=\mathcal{A}\hat{u}_0.$ The function $\hat{u}_0$ is nontrivial, since otherwise $\hat{u}(t,s)\equiv 0$ by~\textup{(\ref{formula_u})} with $w(t)\equiv 0.$ This contradicts to our assumption that $\,\ker(I-\mathcal A)=\{0\}.$

Since the Lyapunov condition holds, it follows from Theorem~\ref{thm_SIAM_2026} that, given $w,$ there exists a unique delay Lyapunov function of equation~\textup{(\ref{eq1})}. It then must satisfy formula~\textup{(\ref{formula_u})} and equation~\textup{(\ref{Fredholm_short_u0})} by Theorem~\ref{thm_repr_formula} and Lemma~\ref{lemma_integral_eq_u0}, respectively.
\end{proof}

\begin{remark}
    Seemingly, the condition $\,\ker(I-\mathcal A)=\{0\}$ obtained in Theorem~\ref{thm_main_gen} is stronger than the Lyapunov condition. That is, there might be the possibility that the uniqueness fails for the equation~\textup{(\ref{Fredholm_short_u0})}, while the Lyapunov condition still holds, and one needs to identify the solution of the equation~\textup{(\ref{Fredholm_short_u0})} that corresponds to the genuine delay Lyapunov function.
\end{remark}

\section{Important particular cases}\label{sec_particular}

\subsection{The case of $a_0,a_1=\textup{const}$}
\label{sec_constant}
If both $a_0,a_1=\textup{const},$ it is natural to consider $u_0(t)\eqd u_0=\textup{const}$ and $w(t)\eqd w=\textup{const}.$ Assuming that this is the case, we get directly from the equation~(\ref{eq_integrodiff_u0}) that
\begin{align*}
\left(2 a_0 + (e^{a_0 h}+e^{-a_0 h})a_1 + a_1 \int_t^{t+h} F(t,\xi)\dd\xi\right)u_0 &= C(t).
\end{align*}
Here, if $a_1\ne 0$ and $|a_0|\ne|a_1|,$ we have
\begin{align*}
\int_t^{t+h} F(t,\xi)\dd\xi &= -\textup{sgn}(a_1) \kappa_1 \int_t^{t+h} e^{2 a_0 (\xi - t)}  \dfrac{\mathcal{J}_1 \left(2|a_1|\sqrt{(\xi-t) (h+t-\xi)}\right)}{\sqrt{(\xi-t) (h+t-\xi)}} \dd\xi\\
&= -\textup{sgn}(a_1) \kappa_1\int_0^{h} e^{2 a_0 \theta}  \dfrac{\mathcal{J}_1 \left(2|a_1|\sqrt{\theta (h-\theta)}\right)}{\sqrt{\theta (h-\theta)}} \dd\theta \\
&= -\textup{sgn}(a_1) \kappa_1 \int_0^{|a_1|h} e^{\frac{2 a_0}{|a_1|} \tau}  \dfrac{\mathcal{J}_1 \left(2\sqrt{\tau (|a_1|h-\tau)}\right)}{\sqrt{\tau (|a_1|h-\tau)}} \dd\tau \\
&= - \left(e^{a_0 h}+e^{-a_0 h}-2\cos \left( \sqrt{a_1^2 - a_0^2} h\right) \right), \\
C(t) &= -w + w a_1e^{-a_0 h} \int_t^{t+h} e^{2a_0(\xi-t)} \mathcal{J}_0 \left(2|a_1|\sqrt{(\xi-t) (h+t-\xi)}\right)\dd\xi\\
&=  -w + w a_1e^{-a_0 h}\int_0^{h} e^{2a_0\theta} \mathcal{J}_0 \left(2|a_1|\sqrt{\theta (h-\theta)}\right)\dd\theta \\
&=-w + w \dfrac{a_1 e^{-a_0 h}}{|a_1|}\int_0^{|a_1|h} e^{\frac{2 a_0}{|a_1|} \tau} \mathcal{J}_0 \left(2\sqrt{\tau (|a_1|h-\tau)}\right)\dd\tau \\
&= w \left(a_1\dfrac{\sin\left( \sqrt{a_1^2 - a_0^2} h\right)}{\sqrt{a_1^2 - a_0^2}}-1\right),
\end{align*}
where the expressions~(\ref{Integral_appendix_1}) and (\ref{Integral_appendix_2}) are used. Hence,
\begin{align}
\label{u0_const}
u_0 &= \dfrac{w}{2\lambda}\dfrac{a_1 \sin\left(\lambda h\right)-\lambda}{a_0 + a_1 \cos \left( \lambda h\right)},\quad \lambda \eqd \sqrt{a_1^2 - a_0^2}.
\end{align}
The expression~(\ref{u0_const}) is still true when $|a_1|<|a_0|$ and, moreover, it is true in the limit when $a_0=a_1.$ Given $u_0,$ it is possible to calculate explicitly the delay Lyapunov function $u(t,s)$ based on the representation formula~(\ref{formula_u}):
\begin{align}
u(t,s) &= \dfrac{u_0}{2} \Biggl(e^{a_0(s-t)} + e^{-a_0(s-t)} - |a_1|(s-t) e^{-a_0(s-t)}\notag\\ &\times\int_0^{s-t} e^{2 a_0\theta} \dfrac{\mathcal J_1\bigl(2|a_1|\sqrt{\theta(s-t-\theta)}\bigr)}{\sqrt{\theta(s-t-\theta)}}\dd\theta \Biggr)\notag\\
&-\dfrac{w}{2}e^{-a_0(s-t)}\int_0^{s-t} e^{2 a_0\theta}\mathcal J_0\bigl(2|a_1|\sqrt{\theta(s-t-\theta)}\bigr) \dd\theta\notag\\
&=u_0 \cos\left(\lambda(s-t)\right) - \dfrac{w}{2\lambda}\sin\left(\lambda (s-t)\right),\quad t\<s\<t+h,
\label{u_tau_const}
\end{align}
where (\ref{Integral_appendix_1}) and (\ref{Integral_appendix_2}) are used again.
We conclude this section with the observation that the expressions (\ref{u0_const}) and (\ref{u_tau_const}) coincide with the known expressions given in \cite{Mondie2012,EgMond2013}, thus making our results consistent with the existing theory for the case of constant coefficients.

\subsection{The constant-sign case}
\label{sec_a1_const_sign}
Another interesting particular case is where the function $a_1$ has a constant sign, i.e., either $a_1(t)<0$ or $a_1(t)>0$ $\forall\,t\in\R.$
It turns out that in this case both functions $u_0(t)$ and $u(t,s)$ can be calculated explicitly as a Fourier series, thus allowing us to prove Theorem~\ref{thm_Lyap_fun_explicit} below. Interestingly, this result is given in terms of the delay Lyapunov functions of the following set of equations with complex-valued constant coefficients,
\begin{equation}
    \label{eq_complex_valued}
\dot{y}(t)=\left(a_0^{*}+\dfrac{i\pi n}{h}\right)y(t) + (-1)^n a_1^* y(t-h),\quad n\in\mathbb{Z}.
\end{equation}
In the sequel, we denote them by $\widetilde{u}_n(\tau)$ and assume that they are
associated with $w=1.$ In accordance with (\ref{u_tau_const}) and (\ref{u0_const}), these functions are explicitly given by
    \begin{align}
\label{u_n_complex_valued}
\widetilde{u}_n(\tau)&=\widetilde{u}_n(0) \cos\left[\hat{\lambda}(n)\tau\right]-\dfrac{1}{2\hat{\lambda}(n)}\sin\left[\hat{\lambda}(n)\tau\right],\quad \tau\in[0,h],\\
\notag
\widetilde{u}_n(0)&=\dfrac{1}{2\hat{\lambda}(n)}\dfrac{(-1)^na_1^*\sin\left[\hat{\lambda}(n) h\right]-\hat{\lambda}(n)}{\left(a_0^{*}+\dfrac{i\pi n}{h}\right)+(-1)^n a_1^{*}\cos\left[\hat{\lambda}(n) h \right]},
\end{align}
where $\hat{\lambda}(n)=\sqrt{a_1^{*2}-\left(a_0^* + \dfrac{\pi n i}{h} \right)^2}.$

\begin{theorem}
\label{thm_Lyap_fun_explicit}
Assume that the Lyapunov condition holds and
$\,\textup{sgn}(a_1)=\textup{const}.$ Then,
    the delay Lyapunov function $u(t,s)$ of equation~\textup{(\ref{eq1})} admits the following series representation:
    \begin{align}
    \label{formula_u_explicit}
u(t,s)&= \rho(t)\rho(s)\sum_{n=-\infty}^{+\infty}\hat{\rho}_w(n)\widetilde{u}_n\bigl(\gamma(s)-\gamma(t)\bigr)e^{\frac{i\pi n}{h}\left(\gamma(t)+\gamma(s)\right)},\quad t\<s\<t+h,
    \end{align}
    where
    \begin{align*}
\rho(t) &= e^{-\int_0^t a_0(\xi)\dd\xi+\frac{a_0^*}{a_1^*}\int_0^t a_1(\tau)\dd\tau},\\
\hat{\rho}_w(n)&=\dfrac{1}{h}\int_0^h\dfrac{w(t)}{\rho^2(t)}e^{-\frac{ 2 \pi n i}{h}\gamma(t)}\dd t,\quad \gamma(t) =\dfrac{1}{a_1^*}\int_0^t a_1(\tau)\dd\tau,
    \end{align*}
and the functions $\widetilde{u}_n(\cdot)$ are defined in \textup{(\ref{u_n_complex_valued})}.
\end{theorem}

The derivation of the formula~(\ref{formula_u_explicit}) is presented in Sections~\ref{sec_u0_const_sign} and \ref{sec_u_const_sign}.

\subsubsection{Calculation of $u_0(t)$}
\label{sec_u0_const_sign}

\begin{proof}[Proof of Theorem~{\upshape\ref{thm_Lyap_fun_explicit}}. Part 1.] 
It turns out that the equation~(\ref{integrodiff_psi}), together with the condition $\psi(t+h)=e^{2(a_0^*+a_1^*) h} \psi(t),$ can be solved explicitly as follows:

\textbf{Step~1. Change of time.} Since $\gamma$ is a strictly increasing function, we can make the following change of variables in the equation~(\ref{integrodiff_psi}): $t_1=\gamma(t),$ $\,\psi(t)=z(\gamma(t))=z(t_1),$ which is motivated by the structure of the equation. This leads us to the following problem for the function $z\!:$
\begin{align}
\label{eq_integral_z}
\dfrac{\dd z(t_1)}{\dd t_1} &=2 a_1^*\kappa z(t_1) + (a_1^*)^2\kappa_1  \int_{t_1}^{t_1+h}\!\!\!\! G_1\bigl(a_1^*(\tau - t_1)\bigr) z(\tau) \dd\tau +  \dfrac{a_1^* f(\gamma^{-1}(t_1))}{a_1(\gamma^{-1}(t_1))}, \\
z(t_1 + h) &= e^{2(a_0^*+a_1^*) h} z(t_1).\notag
\end{align}
It is worthy of mention that the equation~(\ref{eq_integral_z}) is a convolution equation.

\textbf{Step~2.} In order to reduce the problem (\ref{eq_integral_z}) to the periodic problem, we now make the substitution
$$
y(t_1) = e^{-2(a_0^*+a_1^*)t_1} z(t_1),
$$
which brings us to
\begin{align}
\label{problem_y_periodic}
\dfrac{\dd y(t_1)}{\dd t_1} &=- 2\left(a_0^* + a_1^* \cosh[a_0^* h]\right) y(t_1) \\ \notag &+ (a_1^*)^2\kappa_1  \int_{0}^{h} G_1\bigl(a_1^* \theta\bigr)e^{2(a_0^*+a_1^*)\theta} y(t_1+\theta) \dd\theta + \widetilde{f}(t_1), \quad y(t_1 + h) = y(t_1),\\ \notag \widetilde{f}(t_1) &= \dfrac{a_1^* f(\gamma^{-1}(t_1))}{a_1(\gamma^{-1}(t_1))}e^{-2(a_0^*+a_1^*) t_1}.
\end{align}
The source $\widetilde{f}$ is a periodic function of period $h$ as well.

\textbf{Step~3. Solving the problem~(\ref{problem_y_periodic}) by means of a Fourier series.} Since $y$ and $\widetilde{f}$ are the periodic functions in time $t_1,$ we can consider their 
Fourier series expansions:
$$
y(t_1) = \sum_{n=-\infty}^{+\infty} c_n e^{\frac{2\pi n i}{h}t_1},\quad \widetilde{f}(t_1) = \sum_{n=-\infty}^{+\infty} f_n e^{\frac{2\pi n i}{h}t_1}.
$$
Substituting both series in the equation and equating the coefficients with the same powers, we get the following algebraic equations for the Fourier coefficients:
\begin{align*}
&\left[2\alpha_n + 2a_1^* \cosh[a_0^* h] - (a_1^*)^2\kappa_1  \int_{0}^{h} G_1\bigl(a_1^*\theta\bigr)e^{2(\alpha_n+a_1^*)\theta} \dd\theta\right] c_n = f_n,
\end{align*}
where $\alpha_n = a_0^* + \frac{i\pi n}{h}.$ Using (\ref{Integral_appendix_2}), we calculate
\begin{align*}
&\int_{0}^{h} G_1\bigl(a_1^*\theta\bigr)e^{2(\alpha_n+a_1^*)\theta} \dd\theta = \dfrac{1}{a_1^*}\int_{0}^{a_1^*h} \dfrac{\mathcal{J}_1 \left(2\sqrt{y (a_1^*h - y)}\right)}{\sqrt{y (a_1^*h - y)}} e^{2\frac{\alpha_n}{a_1^*} y} \dd y
\\
&=\dfrac{e^{a_0^* h}}{(a_1^*)^2 h}\left(e^{a_0^* h}+e^{-a_0^* h} - 2 (-1)^n\cos\left(\hat{\lambda}(n) h\right)\right),\quad \hat{\lambda}(n)=\sqrt{a_1^{*2}-\alpha_n^2}.
\end{align*}
After substituting all the constants, the expression for the Fourier coefficients $c_n$ simplifies as follows:
\begin{align}
\label{expr_c_n_prelim}
c_n = \dfrac{f_n}{2\left(\alpha_n + (-1)^n a_1^*\cos\left(\hat{\lambda}(n) h\right)\right)}.
\end{align}

\textbf{Step~4. Computation of the source coefficients $f_n.$} It turns out that the source coefficients $f_n$ can be computed explicitly as well. By definition, we have
\begin{align*}
f_n &= \dfrac{1}{h}\int_0^h\widetilde{f}(t_1)e^{-\frac{2\pi n i}{h}t_1}\dd t_1 = \dfrac{a_1^* }{h}\int_0^h  \dfrac{f(\gamma^{-1}(t_1))}{a_1(\gamma^{-1}(t_1))}e^{-2[\alpha_n+a_1^*] t_1}\dd t_1\\ &=\dfrac{1}{ h}\int_0^h  f(t) e^{-2[\alpha_n+a_1^*] \gamma(t)}\dd t.
\end{align*}
Now we substitute the expression for the function $f(t)$ given in Lemma~\ref{lemma_integrodiff_psi}:
\begin{align*}
f_n &= I_1^{(n)} + I_2^{(n)},\\
I_1^{(n)}&=-\dfrac{1}{h}\int_0^h  B(t) w(t) e^{-2[\alpha_n+a_1^*] \gamma(t)}\dd t,
\\
I_2^{(n)}&=\dfrac{e^{-a_0^* h} }{h}\int_0^h  a_1(t)\int_t^{t+h}  G_0 \left( \int_t^\xi a_1(\theta)\dd\theta\right)B(\xi) w(\xi)\dd\xi e^{-2[\alpha_n+a_1^*] \gamma(t)}\dd t.
\end{align*}
First of all, we observe that, with the notation of Theorem~\ref{thm_Lyap_fun_explicit}, $I_1^{(n)}=-\hat{\rho}_w(n).$ To transform the term $I_2^{(n)},$ let us apply Fubini's theorem to it:
\begin{align*}
\int_0^h\int_t^{t+h}Y(\xi,t)\dd\xi\dd t = \int_0^h\int_0^{\xi}Y(\xi,t)\dd t\dd\xi + \int_h^{2h}\int_{\xi-h}^{h}Y(\xi,t)\dd t\dd\xi,
\end{align*}
here $Y$ denotes the integrand  of  the term $I_2^{(n)}.$
An interesting observation is that, due to the periodicity of the functions $a_0$ and $a_1,$ the function $Y$ satisfies $Y(\xi+h,t+h)=Y(\xi,t),$ since
$$
B(\xi+h)e^{-2[\alpha_n+a_1^*] \gamma(t+h)} = B(\xi)e^{-2[\alpha_n+a_1^*] \gamma(t)}.
$$
Hence,
\begin{align*}
I_2^{(n)}&= \int_0^h\int_0^{\xi}Y(\xi,t)\dd t\dd\xi + \int_0^{h}\int_{\xi-h}^{0}Y(\xi,t)\dd t\dd\xi = \int_0^h\int_{\xi-h}^{\xi}Y(\xi,t)\dd t\dd\xi.
\end{align*}
It remains to substitute the integrand of the term $I_2^{(n)}$ here. Using (\ref{Integral_appendix_1}), we first compute
\begin{align*}
&\int_{\xi-h}^{\xi}a_1(t) G_0 \left( \int_t^\xi a_1(\theta)\dd\theta\right)e^{2\left[\frac{\alpha_n}{a_1^*}+1\right]\int_t^\xi a_1(s)\dd s} \dd t \\
&=  \int_0^{a_1^* h} \mathcal J_0 \left(2\sqrt{y(a_1^* h - y)}\right)e^{2\frac{\alpha_n}{a_1^*} y} \dd y = (-1)^n e^{a_0^* h} a_1^* \dfrac{\sin\left(\hat{\lambda}(n) h\right)}{\hat{\lambda}(n)},
\end{align*}
which is constant. Hence,
\begin{align*}
I_2^{(n)}&= (-1)^n a_1^* \dfrac{\sin\left(\hat{\lambda}(n) h\right)}{\hat{\lambda}(n)}\cdot \dfrac{1 }{ h}\int_0^h B(\xi) w(\xi) e^{-2[\alpha_n+a_1^*] \gamma(\xi)}\dd\xi\\ &= (-1)^n a_1^* \dfrac{\sin\left(\hat{\lambda}(n) h\right)}{\hat{\lambda}(n)}\hat{\rho}_w(n).
\end{align*}
We conclude that
\begin{align*}
f_n = \hat{\rho}_w(n)\left[\dfrac{ (-1)^n a_1^*  \sin\left(\hat{\lambda}(n) h\right)}{\hat{\lambda}(n)}-1\right].
\end{align*}
Substituting the calculated source coefficients in~(\ref{expr_c_n_prelim}), we finally obtain the following Fourier coefficients $c_n$ of the function $y(t_1):$
\begin{align}
\label{Fourier_cof_final}
c_n = \dfrac{\hat{\rho}_w(n)}{2 \hat{\lambda}(n)}\dfrac{ (-1)^n a_1^*  \sin\left(\hat{\lambda}(n) h\right) - \hat{\lambda}(n)}{\alpha_n + (-1)^n a_1^*\cos\left(\hat{\lambda}(n) h\right)}.
\end{align}
An interesting observation is that the coefficients (\ref{Fourier_cof_final}) can be expressed in terms of the delay Lyapunov functions of equations
(\ref{eq_complex_valued}) with complex-valued constant coefficients as
$$
c_n = \hat{\rho}_w(n)\widetilde{u}_n(0),
$$
where $\widetilde{u}_n$ is defined in~(\ref{u_n_complex_valued}). We mention that, although equations~(\ref{eq_complex_valued}) for any $n\in\mathbb{Z}$ can be reduced to the same equation with $n=0$ through the exponential change of variables $z(\tau)=e^{\frac{i\pi n}{h}\tau} y(\tau),$ their delay Lyapunov functions seem not be connected so trivially.

\textbf{Step~5. Calculation of $u_0(t).$} It remains to make the inverse substitutions in order to get a series expansion for the initial function $u_0:$
\begin{align}
\notag
u_0(t) &= B^{-1}(t) \psi(t) = e^{-2\int_0^t (a_0(\theta)+a_1(\theta))\dd\theta} z(\gamma(t)) =e^{-2\int_0^t a_0(\theta)\dd\theta+\frac{2a_0^*}{a_1^*}\int_0^t a_1(\theta)\dd\theta} y(\gamma(t))\\
&=\rho^2(t)\sum_{n=-\infty}^{+\infty} \hat{\rho}_w(n)\widetilde{u}_n(0) e^{\frac{2\pi n i}{h}\gamma(t)},
\label{Fourier_expansion_u0}
\end{align}
which coincides with the expression~(\ref{formula_u_explicit}) for $s=t.$
\end{proof}

\begin{remark}
\label{remark_Fourier_singularities}
    The Fourier series for the function $y(t_1)$ with the coefficients (\ref{Fourier_cof_final}) converges absolutely and uniformly.
    Indeed, since $\hat{\rho}_w(n)$ are the Fourier coefficients of a continuous periodic function, by the Parseval's identity they satisfy
    $$
\sum_{n=-\infty}^{+\infty} |\hat{\rho}_w(n)|^2=M<+\infty.
    $$
    There exist a constant $C>0$ and a number $N\in\mathbb{N}_+$ such that 
    $
|\widetilde{u}_n(0)|\< \dfrac{C}{|n|}
    $
    for $|n|\>N.$ By the Cauchy--Schwarz inequality we conclude that
    $$
\sum_{|n|\>N}^{} |c_n|\<C \sum_{|n|\>N}^{} \dfrac{|\hat{\rho}_w(n)|}{|n|}\< C \left(\sum_{|n|\>N}^{} |\hat{\rho}_w(n)|^2 \right)^{1/2}\left( \sum_{|n|\>N}^{} \dfrac{1}{n^2}\right)^{1/2} \< C\pi \sqrt{\dfrac{M}{3}}.
    $$
    It remains to study the singularities of the coefficients $\widetilde{u}_n(0).$ For $n=0,$ $\widetilde{u}_0$ is the delay Lyapunov function of the equation~(\ref{eq1_averaged}) which is non-singular under the Lyapunov condition, see Remark~\ref{remark_Lyapunov_condition}. Next, we observe that $\hat{\lambda}(n)\ne 0$ for $n\ne 0$ and denote
    $$B_n=(-1)^n a_1^*\cos\left[\hat{\lambda}(n) h \right],\quad S_n =\frac{(-1)^na_1^*\sin\left[\hat{\lambda}(n) h\right]}{\hat{\lambda}(n)}.$$ Then, $\widetilde{u}_n(0)=\dfrac{S_n-1}{2(\alpha_n+B_n)}.$ It is easy to verify that $\alpha_n^2-B_n^2 = \hat{\lambda}^2(n)(S_n-1)(S_n+1).$ Hence, for $n\ne 0,$ $\alpha_n+B_n=0$  implies that either $S_n=1$ or $S_n=-1.$ We consider two cases:

    $(a)$ $\alpha_n=-B_n$ and $S_n=1$ imply $\widetilde{u}_n(0)=\dfrac{\alpha_n}{2\hat{\lambda}^2(n)}.$ There is no singularity in this case.

    $(b)$ $\alpha_n=-B_n$ and $S_n=-1$ imply $\widetilde{u}_n(0)=\dfrac{\alpha_n}{\hat{\lambda}^2(n)(S_n+1)}.$

    We conclude that the coefficients $c_n$ may only be singular in the case $(b).$ However, these singularities correspond precisely to the violation of the Lyapunov condition. Indeed, denote the characteristic polynomial of the equation~(\ref{eq1_averaged}) by $f(s)=s-a_0^*-a_1^* e^{-sh}.$ Then,
    $$
f\left(-\frac{i\pi n}{h}\pm i \hat{\lambda}(n)\right) = -(\alpha_n+B_n)\pm i \hat{\lambda}(n)(1+S_n) = 0.
    $$
    Hence, $(b)$ is precisely the case where the equation~(\ref{eq1_averaged}) has two eigenvalues with the sum equal to $-\frac{2\pi n i}{h},$ $n\in\mathbb{Z},$ see
    Remark~\ref{remark_Lyapunov_condition}.
\end{remark}

\subsubsection{Calculation of $u(t,s)$}
\label{sec_u_const_sign}

\begin{proof}[Proof of Theorem~{\upshape\ref{thm_Lyap_fun_explicit}}. Part 2.]
We now substitute the
series expansion~(\ref{Fourier_expansion_u0}) for the function $u_0(t)$ and the expression (\ref{fund_sol_explicit_Psi}) for the fundamental solution in the representation formula~(\ref{formula_u}) in order to get the series expansion 
for the function $u(t,s).$ We obtain that $u (t,s) = \sum_{j=1}^3 I_j$ for $t\<s\<t+h,$ where the terms $I_j$ are explicitly calculated below. For the first term, we have
\begin{align*}
I_1 &= \dfrac{1}{2}\left( u_0(t)e^{-\int_t^s a_0(\theta)\dd\theta}+u_0(s)e^{\int_t^s a_0(\theta)\dd\theta}\right)\\
&= \dfrac{1}{2}e^{-\int_0^t a_0(\theta)\dd\theta-\int_0^s a_0(\theta)\dd\theta}\Sum_{n=-\infty}^\infty \hat{\rho}_w(n) \widetilde{u}_n(0) \left[e^{2\alpha_n\gamma(t)}+e^{2\alpha_n\gamma(s)}\right],
\end{align*}
where $\alpha_n = a_0^* + \frac{i\pi n}{h}.$ The second term is given by
\begin{align*}
I_2 &= \dfrac{1}{2}\int_t^s \left(\dfrac{\partial \Psi(t,s,\xi,\eta)}{\partial \xi} - \dfrac{\partial \Psi(t,s,\xi,\eta)}{\partial \eta} \right)\Biggl|_{\eta=\xi} u_0(\xi) \dd \xi\\
&= - \dfrac{1}{2}\left(\int_t^s a_1(\tau)\dd\tau\right) e^{-\int_t^s a_0(\theta)\dd\theta}\int_t^s e^{2\int_t^\xi a_0(\theta)\dd\theta}\rho^2(\xi)a_1(\xi) \\ &\phantom{=}\times \dfrac{\mathcal J_1 \left(2\sqrt{\int_t^\xi a_1(\tau)\dd\tau \int_\xi^s a_1(\tau_1)\dd\tau_1}\right)}{\sqrt{\int_t^\xi a_1(\tau)\dd\tau \int_\xi^s a_1(\tau_1)\dd\tau_1}} \Sum_{n=-\infty}^\infty \hat{\rho}_w(n) \widetilde{u}_n(0) e^{\frac{2\pi n i}{h}\gamma(\xi)}\dd\xi \\
&= - \dfrac{1}{2}\left(\int_t^s a_1(\tau)\dd\tau\right)e^{-\int_0^t a_0(\theta)\dd\theta-\int_0^s a_0(\theta)\dd\theta}\Sum_{n=-\infty}^\infty \hat{\rho}_w(n) \widetilde{u}_n(0) \\ &\phantom{=}\times \int_t^s
a_1(\xi) \dfrac{\mathcal J_1 \left(2\sqrt{\int_t^\xi a_1(\tau)\dd\tau \int_\xi^s a_1(\tau_1)\dd\tau_1}\right)}{\sqrt{\int_t^\xi a_1(\tau)\dd\tau \int_\xi^s a_1(\tau_1)\dd\tau_1}}e^{2\alpha_n\gamma(\xi)}\dd\xi.
\end{align*}
We now observe that, using (\ref{Integral_appendix_2}), one can calculate the integral
\begin{align*}
&\int_t^s
a_1(\xi) \dfrac{\mathcal J_1 \left(2\sqrt{\int_t^\xi a_1(\tau)\dd\tau \int_\xi^s a_1(\tau_1)\dd\tau_1}\right)}{\sqrt{\int_t^\xi a_1(\tau)\dd\tau \int_\xi^s a_1(\tau_1)\dd\tau_1}}e^{\frac{2\alpha_n}{a_1^*}\int_t^\xi a_1(\tau)\dd\tau}\dd\xi \\ &= \int_0^{\int_t^s a_1(\tau)\dd\tau} \dfrac{\mathcal J_1 \left(2\sqrt{y \left( \int_t^sa_1(\tau)\dd\tau - y \right) }\right)}{\sqrt{y \left( \int_t^sa_1(\tau)\dd\tau - y \right) }}e^{\frac{2\alpha_n}{a_1^*}y} \dd y\\
&= \dfrac{1}{\int_t^s a_1(\tau)\dd\tau} \left(e^{\frac{2\alpha_n}{a_1^*}\int_t^s a_1(\tau)\dd\tau}  - 2e^{\frac{\alpha_n}{a_1^*}\int_t^s a_1(\tau)\dd\tau}\cos\left[\dfrac{\hat{\lambda}(n)}{|a_1^*|}\int_t^s a_1(\tau)\dd\tau\right] +1 \right).
\end{align*}
Plugging this expression back in $I_2,$ we get
\begin{align*}
I_2 
&=- \dfrac{1}{2}e^{-\int_0^t a_0(\theta)\dd\theta-\int_0^s a_0(\theta)\dd\theta}\Sum_{n=-\infty}^\infty \hat{\rho}_w(n) \widetilde{u}_n(0)  \\ &\phantom{=}\times  \left(e^{2\alpha_n\gamma(t)} + e^{2\alpha_n\gamma(s)} - 2e^{\alpha_n(\gamma(t)+\gamma(s))}\cos\left[\dfrac{\hat{\lambda}(n)}{a_1^*}\int_t^s a_1(\tau)\dd\tau\right] \right).
\end{align*}
Finally, we calculate the last term $I_3$ of the representation formula:
\begin{align*}
I_3 &= - \dfrac{1}{2}\int_t^s \Psi(t,s,\xi,\xi)  w(\xi) \dd \xi = - \dfrac{1}{2}e^{-\int\limits_{0}^t a_0(\theta)\textup{d}\theta-\int\limits_{0}^s a_0(\theta)\textup{d}\theta}\int_t^s e^{2\int\limits_{0}^{\xi} a_0(\theta)\textup{d}\theta}w(\xi)\\ &\phantom{=}\,\,\times \mathcal J_0 \left(2\sqrt{\int_t^{\xi} a_1(\tau)\dd\tau \int_{\xi}^s a_1(\tau)\dd\tau}\right) \dd \xi.
\end{align*}
To calculate $I_3,$ we first notice that
\begin{equation}
\label{eq_aux_Fourier_coef}
e^{2\int\limits_{0}^{\xi} a_0(\theta)\textup{d}\theta}w(\xi) = \dfrac{e^{2a_0^*\gamma(\xi)}w(\xi)}{\rho^2(\xi)}.
\end{equation}
Now, let us consider the coefficients
\begin{align*}
\hat{\rho}_w(n)&=\dfrac{1}{h}\int_0^h\dfrac{w(t)}{\rho^2(t)}e^{-\frac{ 2 \pi n i}{h}\gamma(t)}\dd t = \dfrac{a_1^*}{h}\int_0^h\dfrac{w(\gamma^{-1}(\tau))}{\rho^2(\gamma^{-1}(\tau))a_1(\gamma^{-1}(\tau))}e^{-\frac{ 2 \pi n i}{h}\tau}\dd \tau,
\end{align*}
where we make the change of variables $\tau = \gamma(t)$ under the integral. Up to the multiplier $a_1^*,$ these are the Fourier coefficients of an $h$-periodic function
$$
\dfrac{w(\gamma^{-1}(\tau))}{\rho^2(\gamma^{-1}(\tau))a_1(\gamma^{-1}(\tau))} = \dfrac{1}{a_1^*}\sum_{n=-\infty}^{+\infty}\hat{\rho}_w(n) e^{\frac{ 2 \pi n i}{h} \tau}.
$$
Changing the variables back and substituting in~(\ref{eq_aux_Fourier_coef}), we obtain
\begin{align*}
e^{2\int\limits_{0}^{\xi} a_0(\theta)\textup{d}\theta}w(\xi) =  \dfrac{e^{2a_0^*\gamma(\xi)} a_1(\xi) }{a_1^*}\sum_{n=-\infty}^{+\infty}\hat{\rho}_w(n) e^{\frac{ 2 \pi n i}{h} \gamma(\xi)}.
\end{align*}
Plugging this expression into $I_3,$ we can now calculate it as follows:
\begin{align*}
I_3 &=  - \dfrac{1}{2a_1^*}e^{-\int\limits_{0}^t a_0(\theta)\textup{d}\theta-\int\limits_{0}^s a_0(\theta)\textup{d}\theta} \sum_{n=-\infty}^{+\infty}\hat{\rho}_w(n)\int_t^s  a_1(\xi) e^{2\alpha_n\gamma(\xi)}\\ &\phantom{=}\,\,\times \mathcal J_0 \left(2\sqrt{\int_t^{\xi} a_1(\tau)\dd\tau \int_{\xi}^s a_1(\tau)\dd\tau}\right) \dd \xi.
\end{align*}
Again, we first calculate the following integral using~(\ref{Integral_appendix_1}):
\begin{align*}
&\int_t^s  a_1(\xi) e^{\frac{2\alpha_n}{a_1^*}\int_t^{\xi} a_1(\tau)\dd\tau}\mathcal J_0 \left(2\sqrt{\int_t^{\xi} a_1(\tau)\dd\tau \int_{\xi}^s a_1(\tau)\dd\tau}\right) \dd \xi\\
&=\int_0^{\int_t^s a_1(\tau)\dd\tau} e^{\frac{2\alpha_n}{a_1^*}y}\mathcal J_0 \left(2\sqrt{y \left( \int_t^sa_1(\tau)\dd\tau - y \right) }\right)\dd y\\
&=e^{\frac{\alpha_n}{a_1^*}\int_t^s a_1(\tau)\dd\tau}\dfrac{\sin\left[\dfrac{\hat{\lambda}(n)}{|a_1^*|}\int_t^s a_1(\tau)\dd\tau\right]}{\hat{\lambda}(n)}|a_1^*|.
\end{align*}
Thus,
\begin{align*}
I_3 &= - e^{-\int\limits_{0}^t a_0(\theta)\textup{d}\theta-\int\limits_{0}^s a_0(\theta)\textup{d}\theta} \sum_{n=-\infty}^{+\infty}\hat{\rho}_w(n) e^{\alpha_n(\gamma(t)+\gamma(s))} \dfrac{1}{2\hat{\lambda}(n)} \sin\left[\dfrac{\hat{\lambda}(n)}{a_1^*}\int_t^s a_1(\tau)\dd\tau\right].
\end{align*}
Calculating now $u (t,s) = \sum_{j=1}^3 I_j,$ we obtain precisely the expression~(\ref{formula_u_explicit}).
\end{proof}

\section{Stability criterion in terms of the delay Lyapunov function}
\label{sec_stability_criteria}

The aim of this section is to show that, as in the case of constant-coefficient equations, the stability of a linear periodic equation~(\ref{eq1}) can be characterized entirely in terms of its delay Lyapunov function. Although the result is not constructive in terms of stability verification, since its derivation relies on the known stability condition, its theoretical importance is to establish the fundamental possibility of such a characterization. Theorem~\ref{thm_stability_criterion} below is a natural generalization of the stability conditions in terms of delay Lyapunov functions known for the equations with constant coefficients \cite{Mondie2012,EgMond2013}. The series expansion~(\ref{formula_u_explicit}) has been explicitly used in the derivation, thus restricting the result to the case where $\textup{sgn}(a_1)=\textup{const}.$

\subsection{An auxiliary result}

We start with the following auxiliary argument. Consider a function $V(x,y)$ such that $V(x+T,y+T)\equiv V(x,y),$ which is defined in terms of a Fourier series in the variable $x$ as follows:
\begin{align}
\label{Fourier_series_V}
V(x,y) &= \sum_{n=-\infty}^{+\infty} R_n(y-x) e^{\frac{2\pi n i}{T}x},\quad x\<y\<x+T.
\end{align}
Then, the following lemma holds true.
\begin{lemma}
\label{lemma_aux_V}
    Given a continuous periodic function $V$ defined by~\textup{(\ref{Fourier_series_V})}, the inequalities
\begin{align*}
&V(x,x)>0\quad \forall \, x\in[0,T],\\
&|V(x,y)|\<\sqrt{V(x,x)V(y,y)}\quad \forall\, x\in[0,T],\;\forall\, y\in[x,x+T]
\end{align*}
    imply $R_0(0)>0,$ $|R_0(\tau)|\<R_0(0)$ for all $\tau\in[0,T].$
\end{lemma}
\begin{proof}
    With the substitution $\tau=y-x\in[0,T],$ we get
 \begin{align}
V(x,x+\tau) &= \sum_{n=-\infty}^{+\infty} R_n(\tau) e^{\frac{2\pi n i}{T}x},\notag\\
\label{ineq_lemma_V}
\bigl|V(x,x+\tau)\bigr|&\<\sqrt{V(x,x)V(x+\tau,x+\tau)}\quad \forall\, x,\tau\in[0,T].
\end{align}
The expansion~(\ref{Fourier_series_V}) implies
\begin{align*}
R_0(\tau) = \dfrac{1}{T}\int_0^T V(x,x+\tau) \dd x\quad \forall\, \tau\in[0,T].
\end{align*}
In particular,
\begin{align*}
R_0(0) = \dfrac{1}{T}\int_0^T V(x,x) \dd x,
\end{align*}
thus $R_0(0)>0$ follows from $V(x,x)>0$ for all $x\in[0,T].$
Moreover, due to the periodicity of the function $V(x,x)$ we have
\begin{align*}
\dfrac{1}{T}\int_0^T V(x+\tau,x+\tau) \dd x &= \dfrac{1}{T}\int_\tau^{\tau+T} V(y,y) \dd y =\dfrac{1}{T}\int_0^{T} V(x,x) \dd x = R_0(0)\quad \forall\, \tau\in[0,T].
\end{align*}

We now integrate the inequality~(\ref{ineq_lemma_V})  with respect to $x$ from $0$ to $T\!:$
\begin{align*}
&-\dfrac{1}{T}\int_0^T\sqrt{V(x,x)V(x+\tau,x+\tau)}\dd x\<\dfrac{1}{T}\int_0^TV(x,x+\tau)\dd x= R_0(\tau)\\ &\<\dfrac{1}{T}\int_0^T\sqrt{V(x,x)V(x+\tau,x+\tau)}\dd x.
\end{align*}
Using the Cauchy–Schwarz inequality, we can write
\begin{align*}
&\dfrac{1}{T}\int_0^T\sqrt{V(x,x)}\sqrt{V(x+\tau,x+\tau)}\dd x\< \sqrt{\dfrac{1}{T}\int_0^T V(x,x) \dd x}\sqrt{\dfrac{1}{T}\int_0^T V(x+\tau,x+\tau) \dd x}\\ & = \sqrt{R_0(0)} \sqrt{R_0(0)} = R_0(0).
\end{align*}
Together with the previous inequality this implies that $|R_0(\tau)|\<R_0(0)$ for all $\tau\in[0,T].$
\end{proof}

\subsection{Stability criterion}
The exponential stability of the equation~(\ref{eq1}) with $T=h$ can be completely characterized by the exponential stability of the corresponding constant coefficients-equation with averaged coefficients:
\begin{lemma} \textup{\cite{Zverkin}}
\label{lemma_averaged}
    The equation~\textup{(\ref{eq1})} is exponentially stable, if and only if the equation~\textup{(\ref{eq1_averaged})}
is exponentially stable.
\end{lemma}
\begin{remark}
    The equation~(\ref{eq1_averaged}) is a member of the set of equations~(\ref{eq_complex_valued}) with $n=0.$ In the sequel, its delay Lyapunov function $\widetilde{u}_0(\tau)$ is denoted by $u^*(\tau).$
\end{remark}

\begin{lemma} \textup{\cite{EgMond2013}}
\label{lemma_averaged_Lyapunov_Egorov}
The equation~\textup{(\ref{eq1_averaged})} is exponentially stable, if and only if its delay Lyapunov function $u^*(\tau)$ is well-defined on $[0,h]$ and satisfies the inequality
$$
|u^*(\tau)|\<u^*(0)\quad \forall\,\tau\in [0,h].
$$
\end{lemma}
\begin{remark}
It is shown in \cite{EgMond2013} that the above inequality is equivalent to $|u^*(\tau)|<u^*(0)$ $\,\forall\,\tau\in (0,h],$ which implies in particular that $u^*(0)>0.$ 
\end{remark}

Below, we employ Lemmas~\ref{lemma_averaged} and \ref{lemma_averaged_Lyapunov_Egorov} to establish the exponential stability characterization of the equation~\textup{(\ref{eq1})} through the properties of its delay Lyapunov function. The following result naturally extends Lemma~\ref{lemma_averaged_Lyapunov_Egorov} to the case of equation~(\ref{eq1}): 

\begin{theorem}
\label{thm_stability_criterion}
    Assume that $w(t)>0$ $\,\forall\,t\in\R$ and $\textup{sgn}(a_1)=\textup{const}.$ Then, the equation~\textup{(\ref{eq1})} is exponentially stable, if and only if the Lyapunov condition holds and the delay Lyapunov function of the equation~\textup{(\ref{eq1})} satisfies
    \begin{align*}
&u(t,t)>0\quad \forall \, t\in[0,h],\\
&|u(t,s)|\<\sqrt{u(t,t)u(s,s)}\quad \forall\, t\in[0,h],\;\forall\, s\in[t,t+h].
\end{align*}
\end{theorem}
\begin{proof}
    \textbf{Necessity.} It is easy to see that, for exponentially stable equations, $u(t,t)>0$ $\forall\,t\in\R,$ since the value of the complete type functional on a test function $\ph_1$ with $\ph_1(0)=1$ and $\ph_1(\theta)=0$ for $\theta\in[-h,0)$ coincides with $u(t,t).$ Next, it follows from the necessary stability conditions presented in \cite{Gomez2016} that the matrix
    $$
\begin{pmatrix}
    u(t,t) & u(t,s) \\
    u(t,s) & u(s,s)
\end{pmatrix}\geq 0,
    $$
which immediately implies the second required condition. Let us mention that, although the set of the arguments for the above condition is restricted in \cite{Gomez2016}, in fact, their result is more general and holds for all $t,s\in\R.$

    \textbf{Sufficiency.} Let us observe that the series expansion~(\ref{formula_u_explicit}) proven in Theorem~\ref{thm_Lyap_fun_explicit} can be written as
\begin{align*}
u(t,s) &= \rho(t)\rho(s) V(\gamma(t),\gamma(s)),
\end{align*}
where the function $V$ is exactly of the form (\ref{Fourier_series_V}) with $T=h$ and
\begin{align*}
R_n(\tau)=\hat{\rho}_w(n) \widetilde{u}_n(\tau)e^{\frac{i\pi n}{h}\tau}.
\end{align*}
Since the function $\gamma$ is strictly increasing, $\gamma(t+h)=\gamma(t)+h$ and $\rho(t)>0$ $\,\forall\,t\in\R,$ the conditions of the theorem can be written in terms of the function $V$ in the variables $x=\gamma(t)$ and $y=\gamma(s)$ precisely as the conditions of Lemma~\ref{lemma_aux_V}. By Lemma~\ref{lemma_aux_V}, we conclude that
$$
R_0(0)=\hat{\rho}_w(0)u^*(0)>0,\quad |R_0(\tau)|=|\hat{\rho}_w(0)u^*(\tau)|\<R_0(0)\quad \forall\,\tau\in[0,h].
$$
Note that $w(t)>0$ implies
$\hat{\rho}_w(0)>0,$ therefore we get $u^*(0)>0$ and $|u^*(\tau)|\<u^*(0)$ $\forall\,\tau\in[0,h].$ By Lemma~\ref{lemma_averaged_Lyapunov_Egorov}, we conclude that the equation~(\ref{eq1_averaged}) is exponentially stable. Lemma~\ref{lemma_averaged} then allows us to establish the exponential stability of the original equation~(\ref{eq1}).
\end{proof}

\begin{remark}
It is natural to conjecture that Theorem~\ref{thm_stability_criterion} is still true when the function $a_1$ may have the changes of sign and even when $T\ne h.$ Unfortunately, no tool as convenient as the series expansion~(\ref{formula_u_explicit}) is available for establishing a counterpart of the result in those cases.
\end{remark}







\section{A numerical illustration}
\label{sec_numerics}
\begin{figure}[htbp]
    \centering
    \begin{subfigure}{0.48\textwidth}
        \centering
        \includegraphics[width=\textwidth]{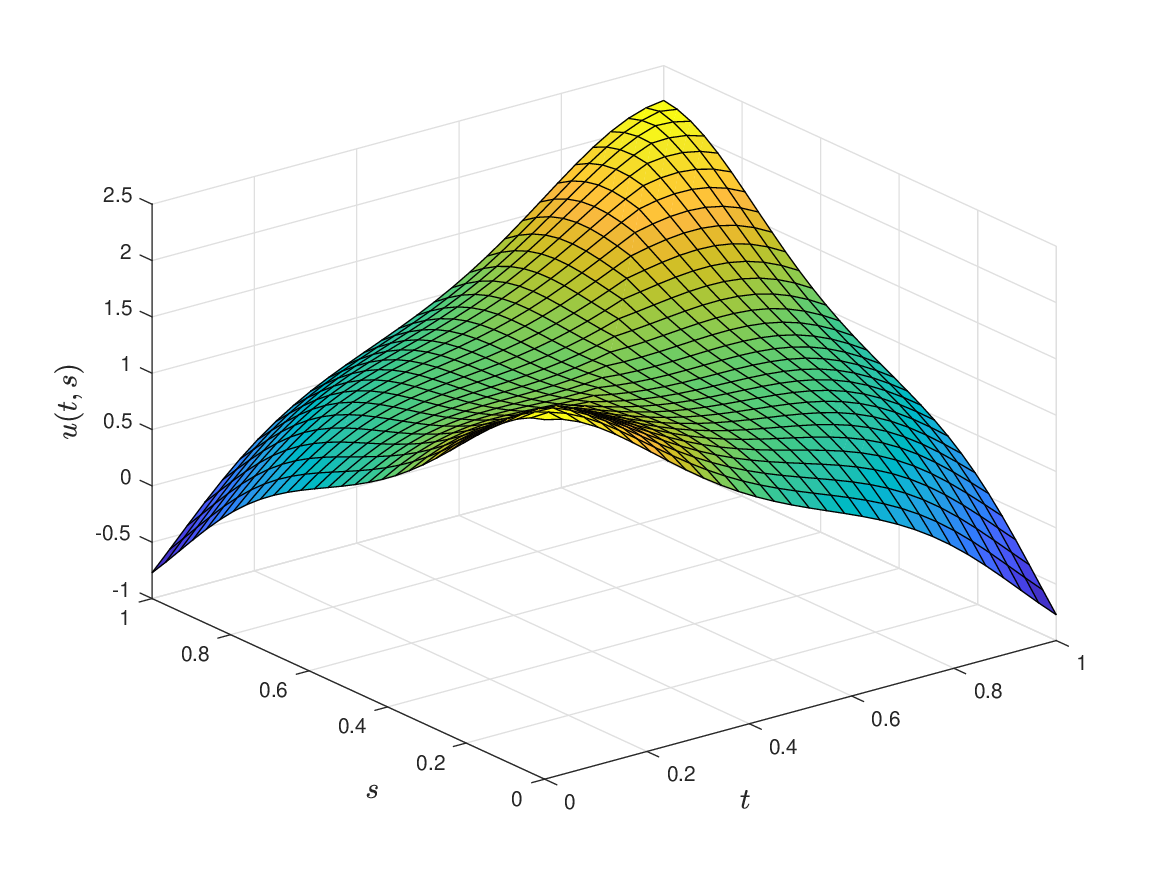}
    \end{subfigure}
    \hfill
    \begin{subfigure}{0.48\textwidth}
        \centering
        \includegraphics[width=\textwidth]{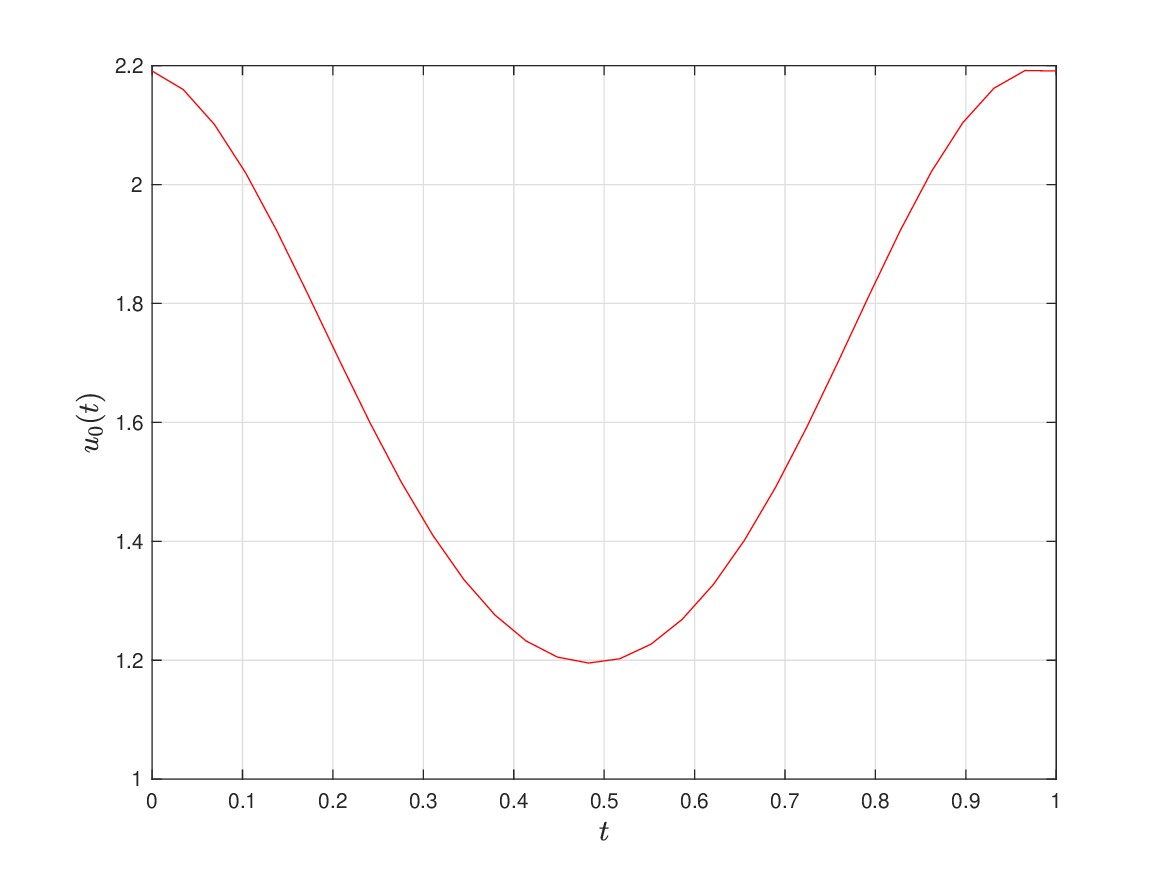}
    \end{subfigure}
    \caption{The functions $u(t,s)$ and $u_0(t),$ $\,t,s\in[0,1],$ for equation~(\ref{eq1}) with $a_0(t)=-1+\sin(2\pi t),$ $a_1(t)=-2-0.5\cos(2\pi t)$ (exp. stable)}
    \label{Fig1}
\end{figure}

\begin{figure}[htbp]
    \centering
    \begin{subfigure}{0.48\textwidth}
        \centering
        \includegraphics[width=\textwidth]{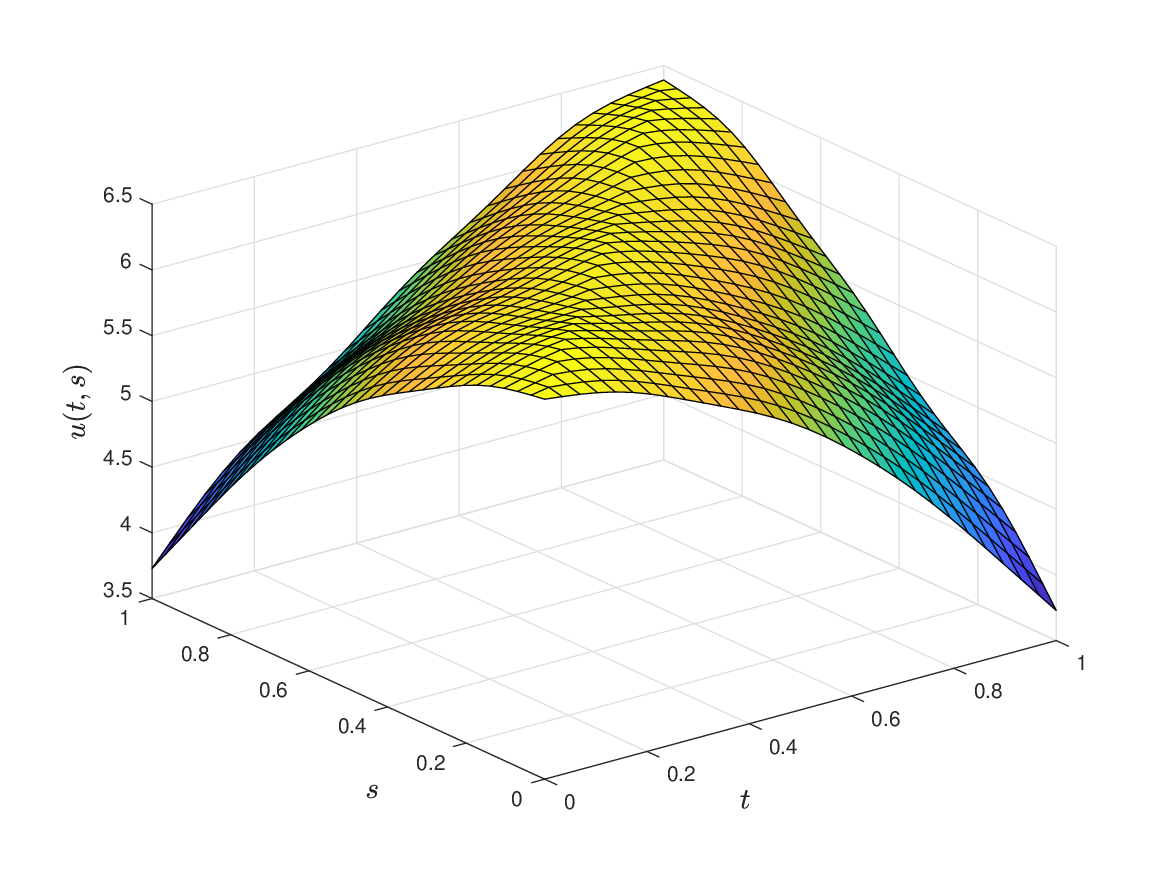}
    \end{subfigure}
    \hfill
    \begin{subfigure}{0.48\textwidth}
        \centering
        \includegraphics[width=\textwidth]{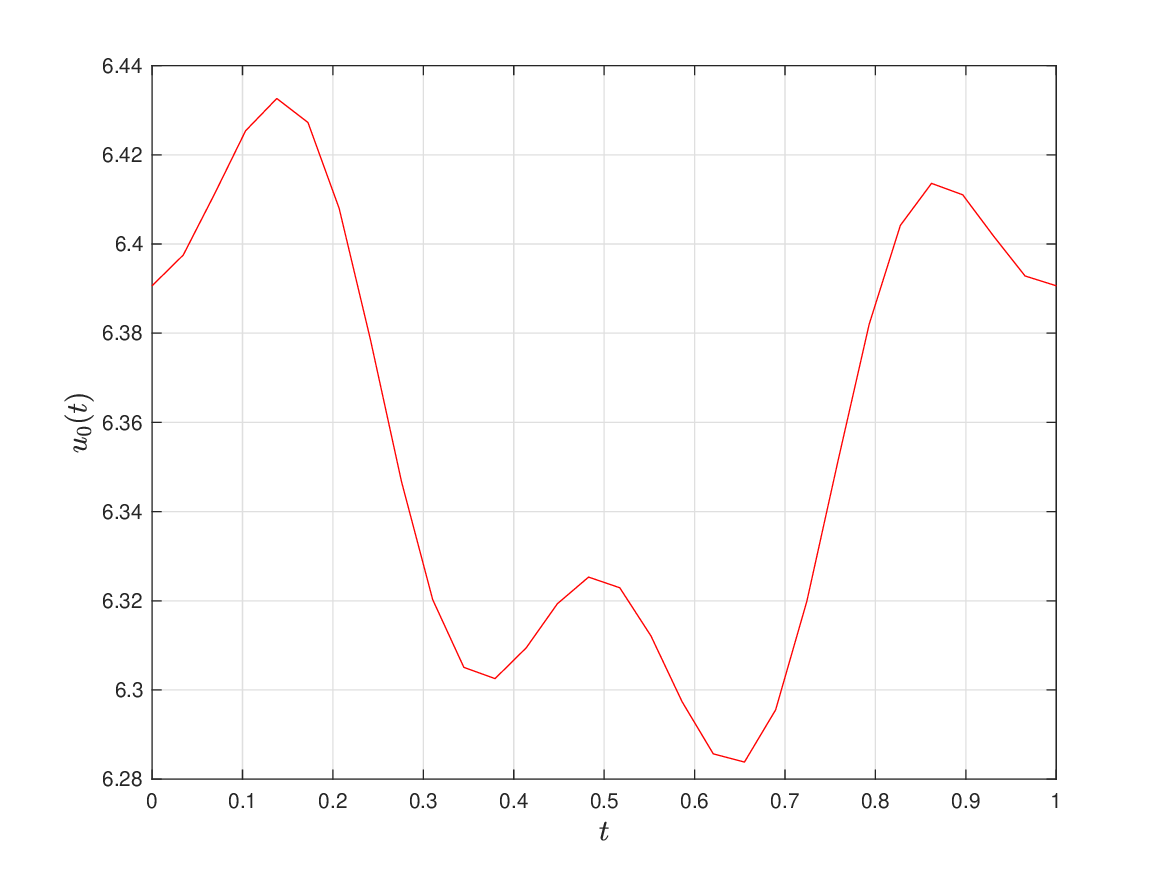}
    \end{subfigure}
    \caption{The functions $u(t,s)$ and $u_0(t),$ $\,t,s\in[0,1],$ for equation~(\ref{eq1}) with $a_0(t)=0.5-0.1\sin(2\pi t),$ $a_1(t)=-1+0.3\sin^3(2\pi t)$ (exp. stable)}
    \label{Fig2}
\end{figure}

\begin{figure}[htbp]
    \centering
    \begin{subfigure}{0.48\textwidth}
        \centering
        \includegraphics[width=\textwidth]{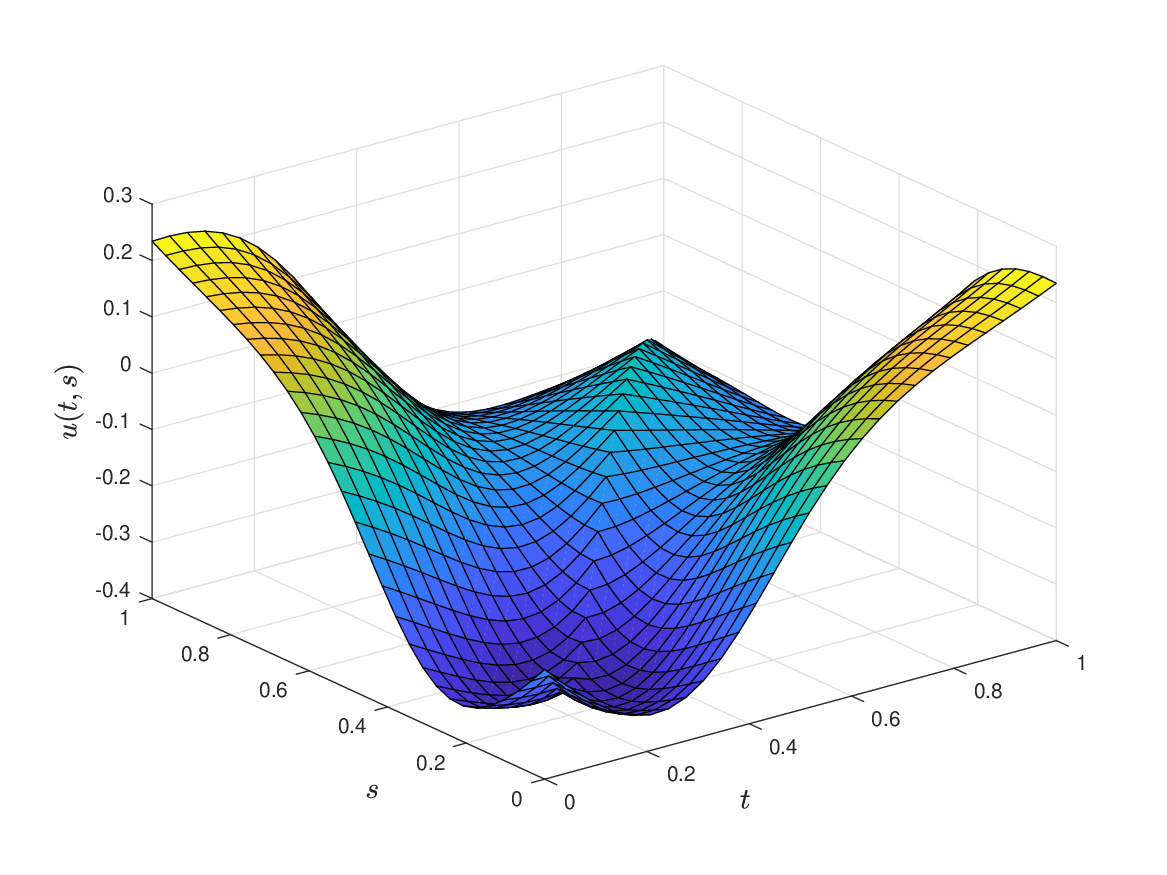}
    \end{subfigure}
    \hfill
    \begin{subfigure}{0.48\textwidth}
        \centering
        \includegraphics[width=\textwidth]{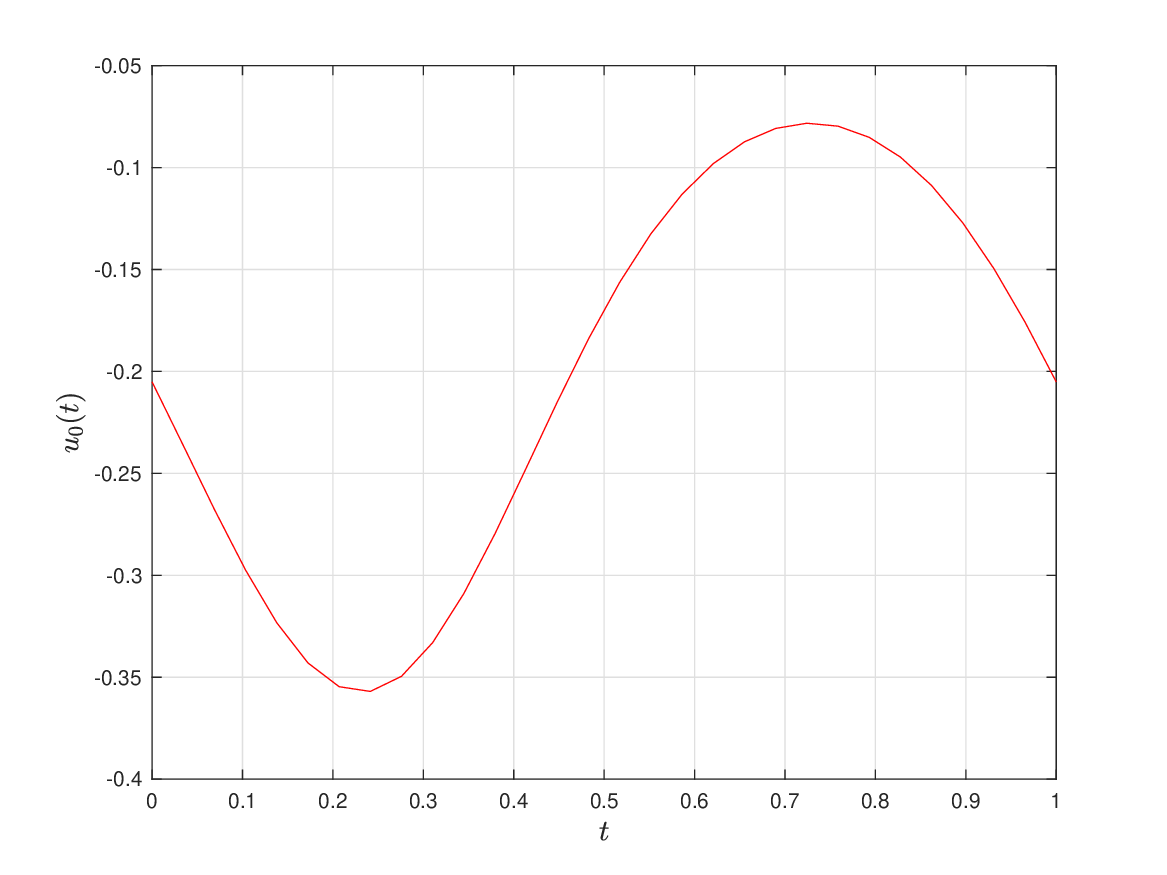}
    \end{subfigure}
    \caption{The functions $u(t,s)$ and $u_0(t),$ $\,t,s\in[0,1],$ for equation~(\ref{eq1}) with $a_0(t)=-2,$ $a_1(t)=-4+2\cos(2\pi t)$ (unstable)}
    \label{Fig3}
\end{figure}

\begin{figure}[htbp]
    \centering
    \begin{subfigure}{0.49\textwidth}
        \centering
        \includegraphics[width=\textwidth]{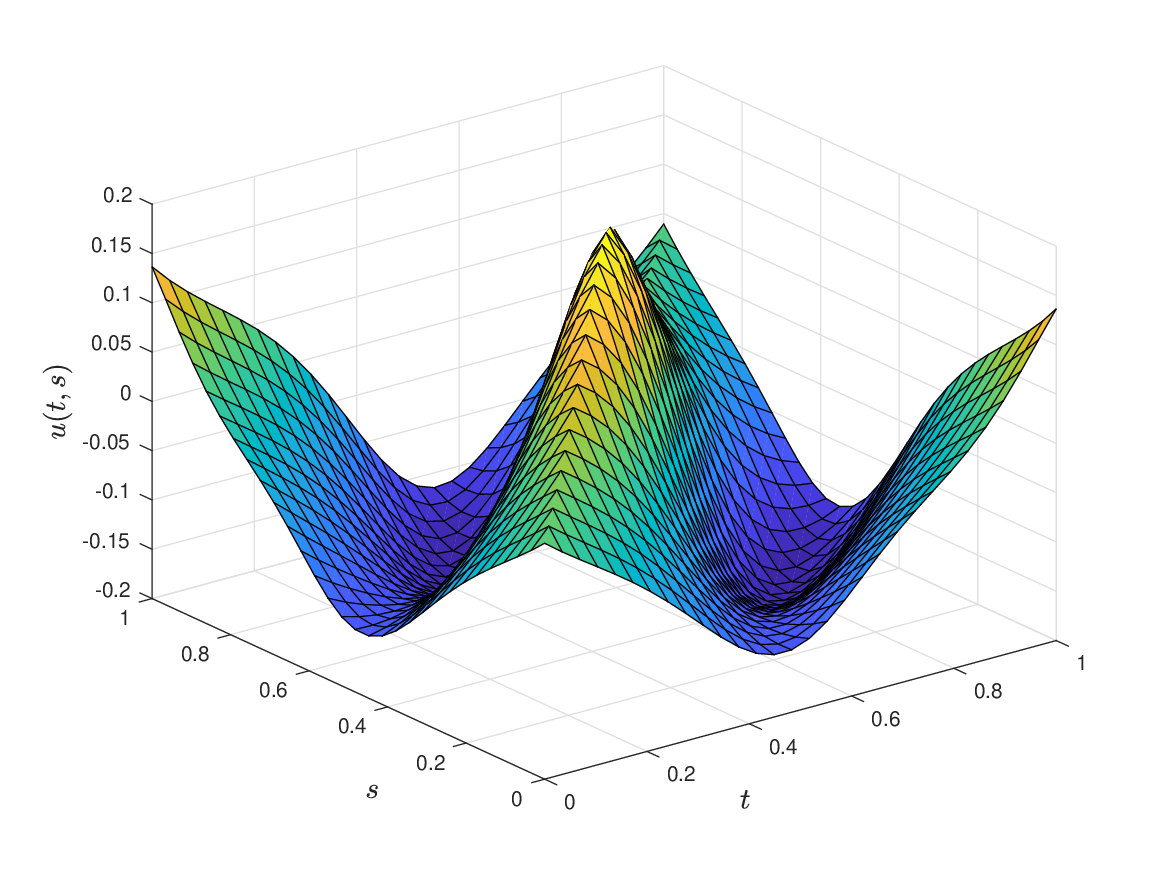}
    \end{subfigure}
    \hfill
    \begin{subfigure}{0.49\textwidth}
        \centering
        \includegraphics[width=\textwidth]{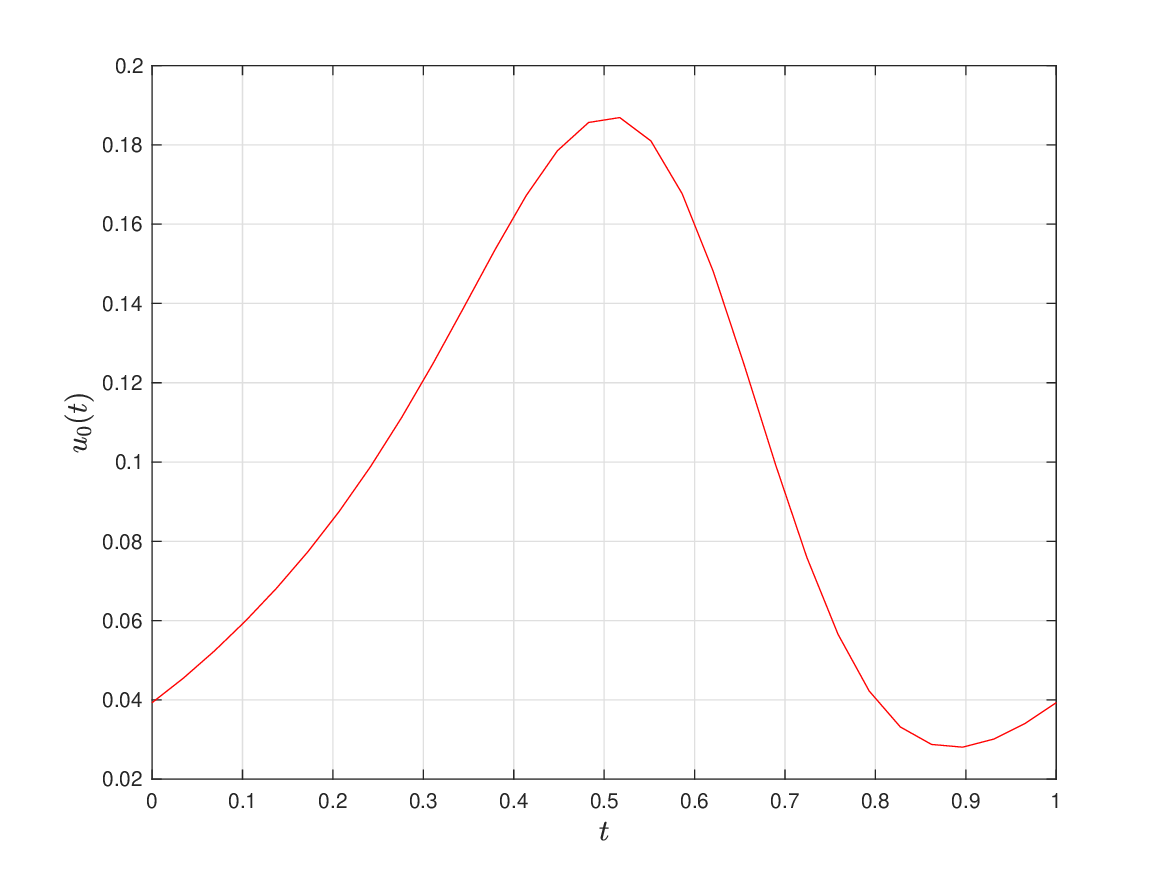}
    \end{subfigure}
    \caption{The functions $u(t,s)$ and $u_0(t),$ $\,t,s\in[0,1],$ for equation~(\ref{eq1}) with $a_0(t)=6-2\sin(2\pi t),$ $a_1(t)=8+2\cos(2\pi t)$ (unstable)}
    \label{Fig4}
\end{figure}

On Figures~\ref{Fig1}--\ref{Fig4}, the plots of the delay Lyapunov functions obtained for different equations with $\textup{sgn}(a_1)=\textup{const}$ by truncating the Fourier series~(\ref{formula_u_explicit}) are presented. We take $h=T=1$ and $w(t)\equiv 1$ for all equations. The plots are consistent with Theorem~\ref{thm_stability_criterion}.

\section{Conclusion}
In this work, an explicit construction of the delay Lyapunov function for a scalar periodic equation with delay is presented. As an exact analogue of the solution to the differential Lyapunov equation for periodic ODEs, this function is potentially useful in all control problems where the Lyapunov equation is typically involved. In particular, the function $u_0(t)$ is useful for the computation of the $\mathcal H_2$ norm of control systems \cite{MichGom2020} and in studying the robustness of periodic equations \cite{Gomez2019_periodic}. Since the robustness can be assessed with respect to delay, our results may be applicable to studying the equations with $T\ne h,$ whose direct stability analysis is much more complicated. The results of this work can potentially be extended, in a less explicit form, to the matrix case and to systems with multiple delays; see \cite{AlVel_Lyap_matr_vector} for preliminary work in this direction.

\backmatter

\bmhead{Acknowledgements}
A preliminary version of Section~\ref{sec_main} has been presented at the \textit{2026 European Control Conference (ECC'2026)}, Reykjavík, Iceland, see \cite{AlVel_Lyap_matr_scalar}.

\section*{Declarations}

\begin{itemize}
\item Funding: Funded by the German Science Foundation (DFG, Deutsche Forschungsgemeinschaft), project 552846308.
\item Conflict of interest: The authors declare no conflict of interest.
\item Use of AI-tools: Remark~\ref{remark_Fourier_singularities} is based on the calculations carried out by Claude (Anthropic). The rest of the work is made by the authors.
\end{itemize}

\begin{appendices}

\section{Some integrals involving Bessel functions}

The aim of this section is to establish the following identities that are frequently used in the paper:
\begin{align}
\label{Integral_appendix_1}
X_0 &= \int_0^a \mathcal{J}_0(2\sqrt{t(a-t)}) e^{s t}\dd t=e^{\frac{as}{2}}\dfrac{\sin(ay)}{y},\\
X_1 &= \int_0^a \dfrac{\mathcal{J}_1(2\sqrt{t(a-t)})}{\sqrt{t(a-t)}} e^{s t}\dd t=\dfrac{1}{a}\Bigl(e^{as} - 2e^{\frac{as}{2}}\cos(ay) +1\Bigr)
\label{Integral_appendix_2}
\end{align}
for any $a\in\R,\; s\in\mathbb{C}.$ Here, $y=\sqrt{1-\dfrac{s^2}{4}}.$
To this end, we need
\begin{align}
\label{identity_AS_1}
\dfrac{1}{z}\cos\sqrt{z^2-2zt} &= \sum_{l=0}^\infty \dfrac{t^l}{l!}j_{l-1}(z),\\
\dfrac{\sin\sqrt{z^2-2zt}}{\sqrt{z^2-2zt}} &=\sum_{l=0}^\infty \dfrac{t^l}{l!}j_{l}(z),\label{identity_AS_2}
\end{align}
where $j_l(z)=\sqrt{\frac{\pi}{2z}}\mathcal J_{l+\frac12}(z)$ are spherical Bessel functions. For~(\ref{identity_AS_1}), we refer to \citep[][fact 10.1.40, p.~439]{AbrStegun}, whereas (\ref{identity_AS_2}) can be obtained by differentiating~(\ref{identity_AS_1}) with respect to $t.$ We note that both (\ref{identity_AS_1}) and (\ref{identity_AS_2}) are entire functions of the complex variable $t.$

\begin{proof}[Proof of identities~\textup{(\ref{Integral_appendix_1})} and \textup{(\ref{Integral_appendix_2})}.]
First of all, with the change of variables $t=\dfrac{a}{2}(1-\cos \theta),$ $\theta\in[0,\pi],$ we arrive at the expressions
\begin{align*}
X_0&=\dfrac12 e^{\frac{as}{2}}\int_0^\pi (a\sin \theta)\mathcal{J}_0(a\sin \theta) e^{-\frac{as}{2} \cos \theta}\dd \theta  ,\\
X_1&=e^{\frac{as}{2}}\int_0^\pi \mathcal{J}_1(a\sin \theta) e^{-\frac{as}{2} \cos \theta}\dd \theta.
\end{align*}
Now, consider
$$
X(a)=\int_0^\pi \mathcal{J}_1(a\sin \theta) e^{b \cos \theta}\dd \theta,\quad Y(a)=\int_0^\pi (a\sin \theta)\mathcal{J}_0(a\sin \theta) e^{b \cos \theta}\dd \theta
$$
for $b\in\mathbb{C}.$ Differentiating the first integral with respect to $a$ and using the well-known identity $$
x \mathcal{J}_1'(x) = x \mathcal{J}_0(x) -  \mathcal{J}_1(x),
$$
we observe that
\begin{equation}
\label{Bessel_aus_XY_a}
    \frac{\dd}{\dd a} (a X(a)) = a X'(a) + X(a) = Y(a).
\end{equation}
We first concentrate on the calculation of $Y(a).$ To do this, we just use the series representation of $\mathcal{J}_0$ and the exponential function, similarly to the computation of the Sonine's first finite integral in \citep[][p.~373]{Watson}, for which $Y(a),$ with $b=0,$ is a particular case:
\begin{align*}
Y(a)&= \int_0^{\pi} (a\sin \theta)\sum_{m=0}^{+\infty}\dfrac{(-1)^m}{m! \Gamma(m+1)} \left( \dfrac{a\sin\theta}{2} \right)^{2m}
\sum_{k=0}^{+\infty} \dfrac{(b \cos \theta)^k}{k!} \dd\theta \\
&=\sum_{m=0}^{+\infty} \sum_{k=0}^{+\infty} \dfrac{a^{2m+1} b^k (-1)^m}{2^{2m}m! k! \Gamma(m+1)}\int_0^{\pi}  (\sin\theta)^{2m+1}
 (\cos \theta)^k \dd\theta.
\end{align*}
It is not difficult to verify that
\begin{align*}
\int_0^{\pi}  (\sin\theta)^{2m+1}
 (\cos \theta)^k \dd\theta = \begin{cases}
     \dfrac{\Gamma(l+\frac12)\Gamma(m+1)}{\Gamma(l+m+\frac32)}, & k=2l,\\
     0, & k=2l+1,
 \end{cases}
\end{align*}
where the expression for even $k$ is given in terms of the beta function $B\left(l+\frac12,m+1\right).$ Substituting this, we get
\begin{align*}
Y(a)&=
\sum_{l=0}^{+\infty}\dfrac{b^{2l}\Gamma(l+\frac12) 2^{l+\frac12} }{(2l)! a^{l-\frac12} } \sum_{m=0}^{+\infty} \dfrac{ (-1)^m }{m! \Gamma(l+m+\frac32)} \left(\dfrac{a}{2}\right)^{2m+l+\frac12} \\
&= \sum_{l=0}^{+\infty}\dfrac{b^{2l}\Gamma(l+\frac12) 2^{l+\frac12} }{(2l)! a^{l-\frac12} } \mathcal{J}_{l+\frac12}(a).
\end{align*}
Now, using the identity
\begin{equation}
\label{Gamma_function_identity}
    \Gamma\left(l+\frac12\right)=\dfrac{(2l)!\sqrt{\pi}}{4^l l!},
\end{equation}
we conclude that
\begin{align*}
Y(a)
&=\sqrt{\pi} \sum_{l=0}^{+\infty}\dfrac{b^{2l} }{ a^{l-\frac12} 2^{l-\frac12} l! } \mathcal{J}_{l+\frac12}(a)
=\sqrt{2a\pi}\sum_{l=0}^{+\infty} \left(\dfrac{b^2}{2a}\right)^{l}\dfrac{1}{l! } \mathcal{J}_{l+\frac12}(a).
\end{align*}
It remains to use~(\ref{identity_AS_2}) in order to get
$$
Y(a) = 2a \dfrac{\sin\sqrt{a^2-b^2}}{\sqrt{a^2-b^2}},
$$
and (\ref{Integral_appendix_1}) follows from substituting $b=-\frac{as}{2}$ and multiplying by $\dfrac12 e^{\frac{as}{2}}.$

In order to compute $X(a),$ we now use (\ref{Bessel_aus_XY_a}) and integrate the series that we obtained for $Y(a)$ from $0$ to $a\!:$
\begin{align*}
&a X(a) = \int_0^a \sqrt{2x\pi}\sum_{l=0}^{+\infty} \left(\dfrac{b^2}{2x}\right)^{l}\dfrac{1}{l! } \mathcal{J}_{l+\frac12}(x) \dd x = 
\sqrt{2\pi}\sum_{l=0}^{+\infty}\dfrac{1}{l!} \left(\dfrac{b^2}{2}\right)^{l} \int_0^a x^{\frac12-l}\mathcal{J}_{l+\frac12}(x) \dd x.
\end{align*}
Using the series representation of Bessel functions again, we 
compute the integrals
\begin{align*}
&\int_0^a x^{\frac12-l}\mathcal{J}_{l+\frac12}(x) \dd x = \int_0^a x^{\frac12-l} \sum_{m=0}^{+\infty}\dfrac{(-1)^m}{m! \Gamma(m+l+\frac32)} \left( \dfrac{x}{2} \right)^{2m+l+\frac12} \dd x \\
&=\sum_{m=0}^{+\infty}\dfrac{(-1)^m}{m! \Gamma(m+l+\frac32) 2^{2m+l+\frac12}}\int_0^a x^{2m+1}\dd x = \sum_{m=0}^{+\infty}\dfrac{(-1)^m}{m! \Gamma(m+l+\frac32) 2^{2m+l+\frac12}} \dfrac{a^{2m+2}}{2m+2} \\
&= -\sum_{k=1}^{+\infty} \dfrac{(-1)^k }{k! \Gamma(k+l+\frac12) } \left(\dfrac{a}{2}\right)^{2k+l-\frac12} a^{\frac12-l} = -a^{\frac12-l} \mathcal{J}_{l-\frac12}(a) + \dfrac{1}{\Gamma(l+\frac12) 2^{l-\frac12}}.
\end{align*}
Substituting this expression back, we further get
\begin{align*}
X(a) &= - \frac{\sqrt{2\pi}}{a}\sum_{l=0}^{+\infty}\dfrac{1}{l!} \left(\dfrac{b^2}{2}\right)^{l} a^{\frac12-l} \mathcal{J}_{l-\frac12}(a) + \frac{\sqrt{2\pi}}{a}\sum_{l=0}^{+\infty}\dfrac{1}{l!} \left(\dfrac{b^2}{2}\right)^{l}\dfrac{1}{\Gamma(l+\frac12) 2^{l-\frac12}}.
\end{align*}
Here, the first series happens to have the form~(\ref{identity_AS_1}), thus we conclude that it equals
\begin{align*}
 -\sqrt{\frac{2\pi}{a}}\sum_{l=0}^{+\infty}\dfrac{1}{l!} \left(\dfrac{b^2}{2a}\right)^{l} \mathcal{J}_{l-\frac12}(a)= -\dfrac{2}{a}\cos\sqrt{a^2-b^2}.
\end{align*}
To transform the second series, we again use identity~(\ref{Gamma_function_identity}):
\begin{align*}
\frac{\sqrt{2\pi}}{a}\sum_{l=0}^{+\infty}\dfrac{1}{l!} \left(\dfrac{b^2}{2}\right)^{l}\dfrac{1}{\Gamma(l+\frac12) 2^{l-\frac12}} = \dfrac{2}{a} \sum_{l=0}^{+\infty} \dfrac{b^{2l}}{(2l)!} = 
\dfrac{2}{a}\cosh(b) = \dfrac{e^b+e^{-b}}{a}.
\end{align*}
Combining the last two expressions, we finally obtain that
$$
X(a) = \dfrac{1}{a}\left(e^b+e^{-b}-2\cos\sqrt{a^2-b^2}\right),
$$
which yields~(\ref{Integral_appendix_2}) by substituting $b=-\frac{as}{2}$ and multiplying by $e^{\frac{as}{2}}.$ We note that~(\ref{Integral_appendix_2}) still holds in the limit when $a=0.$
\end{proof}


%


\end{appendices}



\end{document}